\documentclass[11pt,a4paper,reqno]{amsart}
\usepackage[T1]{fontenc}
\usepackage[utf8]{inputenc}
\usepackage{lmodern,microtype}
\usepackage{amssymb,mathtools}
\usepackage[a4paper,top=2.7cm,bottom=2.7cm,left=2.7cm,right=2.7cm]{geometry}
\usepackage{booktabs,array,enumitem}
\usepackage{tikz}
\usepackage[colorlinks=true,linkcolor=blue!50!black,citecolor=green!35!black,urlcolor=blue!50!black]{hyperref}
\usepackage[capitalise,noabbrev]{cleveref}
\hypersetup{pdftitle={Graded characters of Dahmen-Micchelli spaces and equivariant arithmetic Tutte polynomials},pdflang={en}}

\theoremstyle{plain}
\newtheorem{theorem}{Theorem}[section]
\newtheorem{proposition}[theorem]{Proposition}
\newtheorem{lemma}[theorem]{Lemma}
\newtheorem{corollary}[theorem]{Corollary}
\newtheorem{maintheorem}{Theorem}

\theoremstyle{definition}
\newtheorem{definition}[theorem]{Definition}
\newtheorem{example}[theorem]{Example}
\theoremstyle{remark}
\newtheorem{remark}[theorem]{Remark}
\numberwithin{equation}{section}
\crefname{maintheorem}{Theorem}{Theorems}
\crefname{step}{Step}{Steps}

\setlist[itemize]{leftmargin=2em,topsep=3pt,itemsep=2pt}
\setlist[enumerate]{leftmargin=2.3em,topsep=3pt,itemsep=2pt}

\newcommand{\Estr}{E_{\mathrm{str}}}
\newcommand{\cs}{\chi_{\mathrm{str}}}
\newcommand{\T}{\mathbb T}\newcommand{\Z}{\mathbb Z}\newcommand{\Qq}{\mathbb Q}\newcommand{\R}{\mathbb R}\newcommand{\Cc}{\mathbb C}
\newcommand{\WW}{\mathcal W^{+}}\newcommand{\Ph}{\Phi^{+}}
\newcommand{\GL}{\mathrm{GL}}\newcommand{\SL}{\mathrm{SL}}\newcommand{\Sp}{\mathrm{Sp}}\newcommand{\PGL}{\mathrm{PGL}}
\newcommand{\Hc}[2][\varepsilon]{\text{\hyperref[hyp]{\textup{(}$\mathrm H^{#1}_{#2}$\textup{)}}}}
\newcommand{\Sc}[2][\varepsilon]{\mathcal S^{#1}_{#2}}
\newcommand{\tn}{\widetilde\nabla}
\newcommand{\mt}{\widetilde m}
\newcommand{\FF}{\mathcal F}
\DeclareMathOperator{\Vol}{Vol}\DeclareMathOperator{\rk}{rk}\DeclareMathOperator{\tr}{tr}
\DeclareMathOperator{\Hom}{Hom}\DeclareMathOperator{\sgn}{sgn}\DeclareMathOperator{\im}{Im}
\DeclareMathOperator{\Exp}{Exp}\DeclareMathOperator{\Log}{Log}\DeclareMathOperator{\ch}{ch}\DeclareMathOperator{\cyc}{cyc}
\newcommand{\DM}{\mathrm{DM}}
\newcommand{\St}{\mathrm{St}}

\begin{document}

\title[Graded characters of Dahmen--Micchelli spaces]{Graded characters of Dahmen--Micchelli spaces and equivariant arithmetic Tutte polynomials}
\author{Luca Moci}
\address{Dipartimento di Matematica, Universit\`a di Bologna, Piazza di Porta San Donato 5, 40126 Bologna, Italy}
\email{luca.moci2@unibo.it}
\date{December 28, 2026}

\begin{abstract}
Let $X$ be a finite list of vectors in a lattice $M$, stable up to signs under a finite group $W\subset\GL(M)$; the guiding example comes from the nonzero weights of a self-dual representation of a reductive group, with the action of the Weyl group. The Dahmen--Micchelli space of $X$, whose Hilbert series is a specialization of the arithmetic Tutte polynomial, is then a graded representation of $W$, and so are its analogues on the $W$-stable cosets $c+M$. We prove a formula for their graded characters. Under a hypothesis on the zonotope of $X$, the character at $w\in W$ is an Euler characteristic integral over the fixed locus of $w$ in a compact torus, divided by the characteristic polynomial of $w$; in general, correction terms indexed by the flats of $X$ appear. We then define an equivariant arithmetic Tutte polynomial, with coefficients in the representation ring of $W$, which specializes to these characters and whose value at $(2,1)$ is the permutation representation on the points of $c+M$ in the zonotope. In type $A$ we obtain closed generating functions in all ranks.
\end{abstract}

\maketitle
\setcounter{tocdepth}{1}
\tableofcontents

\section{Introduction}

Three classical objects are attached to a finite list $X$ of vectors in a lattice $M$. The \emph{arithmetic Tutte polynomial} $M_X(x,y)$ records the ranks of the sublists of $X$ together with the indices of the sublattices that they generate~\cite{Mo12,DM13}; it governs the combinatorics and the topology of the toric arrangement defined by $X$, as well as several enumerative problems on graphs and polytopes~\cite{DM12,DM13b,BM14}. The \emph{zonotope} $Z_X$ is the Minkowski sum of the segments $[-\frac a2,\frac a2]$, $a\in X$; its volume and the corresponding counts of lattice points are values of $M_X$~\cite{Mo12,DM12}. The \emph{(discrete) Dahmen--Micchelli space} $\DM(X)$ is the finite-dimensional space of the functions on the lattice that are annihilated by certain difference operators; it was introduced in~\cite{DaMi85,DaMi88} in the study of box splines and vector partition functions; see the book~\cite{DCP11}. This space is graded, and its Hilbert series, with degrees counted from the top, is the specialization $M_X(1,t)$~\cite{Mo12}.

In many situations of interest the list has symmetries. The guiding example comes from a self-dual representation $V$ of a reductive group $G$: its nonzero weights occur in pairs $\pm\beta$, and the list $X$ that contains one weight for each pair, with multiplicities, is stable up to signs under the Weyl group $W$. Then $\DM(X)$ is a graded representation of $W$, of which $M_X(1,t)$ records only the graded dimension. Two questions arise naturally.
\begin{itemize}
\item What is the graded character of $\DM(X)$?
\item Is there a $W$-equivariant arithmetic Tutte polynomial of which this character is the specialization at $x=1$?
\end{itemize}
The purpose of this paper is to answer both.

The answer to the first question is a trace formula valid for every list (\cref{thm:trace}). When no lattice point lies on certain faces of the zonotope, this formula takes a particularly simple form: the character at $w\in W$ is an integral with respect to the Euler characteristic over the fixed locus of $w$ in a compact torus, divided by the characteristic polynomial of $w$ (\cref{main:A}). In general the two quantities may differ, and their difference is accounted for by the Dahmen--Micchelli spaces of the flats of $X$ (\cref{main:B}). The same spaces answer the second question: they are the building blocks of a polynomial $M^W_X(x,y)$ with coefficients in the representation ring of $W$, which specializes to the Dahmen--Micchelli space at $x=1$ and whose value at $(2,1)$ is the permutation representation of $W$ on the lattice points of the closed zonotope (\cref{main:C}). All these results are in fact established for spaces of functions on an arbitrary $W$-stable coset $c+M$ of the lattice, and for a suitable coset the polynomial $M^W_X$ refines the arithmetic Tutte polynomial.

The questions originate in geometry. Under suitable assumptions on $V$, Satriano and Usatine~\cite{SU26} recently expressed the stringy $E$-function of the quotient $V/G$ as an average over $W$ of polynomials of Tutte type divided by characteristic polynomials, which is precisely the shape of the characters computed here. This motivation is discussed in \cref{sub:motivation}; our statements, however, concern only lists of vectors, lattices and finite groups, and they can be read with no knowledge of stringy invariants.

\subsection{Main results}\label{sub:main}
Throughout the paper, $M$ is a lattice of rank $r$, $W\subset\GL(M)$ is a finite group, and $X$ is a finite list of nonzero elements of $M$ that spans $M_\R=M\otimes\R$ and is stable under $W$ \emph{up to signs} (\cref{sub:data}). We also fix a coset $c+M\subset M_\R$ that is stable under $W$. A \emph{cocircuit} of $X$ is a minimal sublist $A$ such that $X\setminus A$ does not span $M_\R$. The space $\DM_c(X)$ consists of the functions $f\colon c+M\to\Cc$ such that $\nabla_Af=0$ for every cocircuit $A$ of $X$, where $\nabla_A$ is the composition of the difference operators $\nabla_af(\lambda)=f(\lambda)-f(\lambda-a)$, $a\in A$; for $c=0$ it is the space $\DM(X)$ considered above. The group $W$ acts on it by $(wf)(\lambda)=f(w^{-1}\lambda)$.

The elements of $\DM_c(X)$ are sums of products of a polynomial and a character of finite order (\cref{sub:space}). The space is graded by \emph{cograde}, which is the distance from the top degree of the polynomials attached to a given character. For instance, if $M=\Z$ and $X$ consists of $n$ copies of $1$, then $\DM_0(X)$ is the space of the polynomials of degree less than $n$ in a variable $z$, and $z^j$ has cograde $n-1-j$. For a graded representation $E=\bigoplus_kE_k$ we write $\tr(w\,|\,E)(t)=\sum_kt^k\tr(w\,|\,E_k)$.

Let $\T=\Hom(M,\R/\Z)$ be the compact torus with character lattice $M$, and for $x\in\T$ let $h_X(x)$ be the number of elements $a\in X$ with $a(x)=0$. For $w\in W$ let $\T^w$ be the fixed locus of $w$, let $\Delta_w(t)$ be the characteristic polynomial of $w$ on $M_\R/M_\R^w$, and let $\zeta^c_w$ be the locally constant character $x\mapsto e^{2\pi i(w^{-1}c-c)(x)}$ of $\T^w$ (\cref{sub:eps}). Integrals are taken with respect to the Euler characteristic with compact support, denoted by $\chi$. A face of a polytope is \emph{parallel} to a vector if the vector lies in the linear space of the directions of the face.

\begin{maintheorem}[\cref{thm:char,prop:t1}]\label{main:A}
Let $\varepsilon\in M_\R$ be a vector fixed by $W$, possibly zero, and assume that no proper face of $Z_X$ parallel to $\varepsilon$ contains a point of $c+M$. Then, for every $w\in W$,
\[
\tr\bigl(w\,|\,\DM_c(X)\bigr)(t)=\frac1{\det(t-w\,|\,M_\R)}\int_{\T^w}\zeta^c_w\,t^{\,h_X}\,d\chi .
\]
Moreover, as an ungraded representation, $\DM_c(X)$ is the permutation representation of $W$ on the set $\Sc c$ of the points of $c+M$ that lie in the translate $Z_X+u\varepsilon$ of the zonotope, for $u>0$ small.
\end{maintheorem}

For $\varepsilon=0$ the hypothesis says that no point of $c+M$ lies on the boundary of the zonotope, and $\Sc[0]c$ is the set of all the points of $c+M$ in $Z_X$; a nonzero $\varepsilon$ weakens the hypothesis. The formula for the character does not involve $\varepsilon$, and in fact it holds under a weaker condition, which depends on $w$ and not on $\varepsilon$ (\cref{thm:char}).

For $c=0$ the right-hand side is $M_{\pi_w(X)}(1,t)/\Delta_w(t)$, where $\pi_w(X)$ is the image of $X$ in the finitely generated abelian group $M/(w-1)M$; the character is then the quotient of an arithmetic Tutte polynomial by a characteristic polynomial. \Cref{main:A} is deduced from a formula that holds for every $X$ and every $c$ (\cref{thm:trace}), which expresses $\det(t-w\,|\,M_\R)\cdot\tr(w\,|\,\DM_c(X))(t)$ as a signed sum over the sublists of $X$ that span $M_\R$ and are stable under $w$ up to signs. For $w=1$ this formula reduces to the expansion $(t-1)^rM_X(1,t)=\sum_Cm(C)(t-1)^{|C|}$, where $C$ ranges over the sublists that span $M_\R$ and $m(C)$ is the index in $M$ of the sublattice generated by $C$. The proof uses a Koszul complex over the Stanley--Reisner ring of the dual matroid.

When the hypothesis on the zonotope is dropped, the integral of \cref{main:A} is still computed by Dahmen--Micchelli spaces, but those of the flats of $X$ also contribute. A \emph{flat} $F$ is the sublist of all the elements of $X$ that lie in a subspace $U_F$ spanned by elements of $X$. We attach to it the space $\DM_F$, which is the Dahmen--Micchelli space of the list $F$ on the coset $(c+\frac12\sum_{a\in X\setminus F}a+M)\cap U_F$ of $M\cap U_F$, and is $0$ if this intersection is empty; and, for every $w\in W$ such that $wF=F$, the sign $\sigma_F(w)=\pm1$ with which $w$ acts on the product of the elements of $X\setminus F$ in the symmetric algebra of $M_\R$ (\cref{def:flat}).

\begin{maintheorem}[\cref{thm:exact}]\label{main:B}
For every $w\in W$,
\[
\frac1{\det(t-w\,|\,M_\R)}\int_{\T^w}\zeta^c_w\,t^{\,h_X}\,d\chi=\sum_{F}\sigma_F(w)\ \frac{\det(1-w\,|\,M_\R/U_F)}{\det(t-w\,|\,M_\R/U_F)}\ \tr\bigl(w\,|\,\DM_F\bigr)(t),
\]
where $F$ ranges over the flats of $X$ such that $wF=F$ and $w$ has no nonzero fixed vector in $M_\R/U_F$. The term with $F=X$ is $\tr(w\,|\,\DM_c(X))(t)$.
\end{maintheorem}

Thus, when the hypothesis of \cref{main:A} fails, the left-hand side may have poles at roots of unity, and these poles are produced by the faces of the zonotope that contain points of $c+M$ (\cref{cor:poles}).

The spaces $\DM_F$ also provide the answer to the second question.

\begin{maintheorem}[\cref{prop:MWprop,thm:closed}]\label{main:C}
Let
\[
M^W_X(x,y)=\sum_{F\text{ flat of }X}(x-1)^{\,r-\rk F}\ \bigl[\sigma_F\otimes\DM_F\bigr](y),
\]
where $[\,\cdot\,](y)$ denotes the class of a graded representation in the representation ring of $W$, with $y$ recording the cograde. Then:
\begin{enumerate}
\item the coefficients of $M^W_X$, as a polynomial in $x-1$ and $y$, are classes of genuine representations of $W$, and $M^W_X(1,y)=[\DM_c(X)](y)$;
\item if $c=\frac12\sum_{a\in X}a$, taking dimensions in $M^W_X(x,y)$ gives the arithmetic Tutte polynomial $M_X(x,y)$;
\item $M^W_X(2,1)$ is the permutation representation of $W$ on the set $(c+M)\cap Z_X$ of the points of $c+M$ in the closed zonotope.
\end{enumerate}
\end{maintheorem}

The definition of $M^W_X$ is not ad hoc: it is the bigraded character of a filtered space of functions studied by De Concini, Procesi and Vergne~\cite{DPV1,DPV}. Positivity holds in the variables $x-1$ and $y$, and not in general in $x$ and $y$ (\cref{rem:special}). Part~(3) is the equivariant analogue of the classical fact that $M_X(2,1)$ counts the lattice points of a zonotope~\cite{Mo12,DM12}.

These theorems are complemented by the following results.
\begin{itemize}
\item The value at $t=1$ of the right-hand side of \cref{main:A} is either $0$ or the volume of the part of $Z_X$ fixed by $w$ (\cref{prop:vol}). When $W$ is a Weyl group, this gives a formula for the number of strictly dominant points of $c+M$ in the zonotope as an alternating sum of such volumes (\cref{cor:shift}).
\item The hypothesis of \cref{main:A} is sufficient but not necessary (\cref{ex:notnec}). For $\varepsilon=0$ and $c\in\{0,\rho\}$, it fails for every list when $M$ is the weight lattice of an irreducible root system not of type $C_n$ (\cref{prop:never}).
\item For the lists $X_{n,e}$ made of $e$ copies of the positive roots of type $A_{n-1}$, that is, for complete graphs with edges of multiplicity $e$, the graded Frobenius characteristics of $\DM(X_{n,e})$ and of $M^W_{X_{n,e}}$ are given, for all $n$ at once, by plethystic formulas (\cref{prop:typeA}). By a recent theorem of Letellier and Rodriguez Villegas~\cite{LRV}, these characteristics encode the multiplicities of the unipotent characters in the tensor powers of the Steinberg character of $\GL_n(\mathbb F_q)$.
\end{itemize}

All statements are formulated for an arbitrary $W$-stable coset $c+M$. This generality is essential, for three reasons. First, when $W$ is a Weyl group and $\rho$ is the half-sum of the positive roots, the coset of $c=\rho$ is the one that appears in the geometric application described below, and the multiplicity of the sign character in $\DM_\rho(X)$ counts dominant weights (\cref{prop:t1}). Second, the coset of $c=\frac12\sum_{a\in X}a$ is the one for which $M^W_X$ refines $M_X$. Third, the proof of \cref{main:B} applies \cref{thm:trace} to each flat, and there one meets cosets that do not come from any half-sum of roots.

\subsection{Geometric motivation}\label{sub:motivation}
This subsection describes the geometric problem from which the above questions arose; nothing in it is used in the proofs.

Let $G$ be a connected complex reductive group with maximal torus $T$, character lattice $M$ and Weyl group $W$, and let $V$ be a finite-dimensional representation of $G$ which is \emph{symmetric}, in the sense that the weights $\beta$ and $-\beta$ occur in $V$ with the same multiplicity; equivalently, $V$ is self-dual. The quotient $V/G=\operatorname{Spec}\Cc[V]^G$ is in general a singular affine variety. To a variety with Gorenstein canonical singularities Batyrev~\cite{Ba98} attaches the \emph{stringy $E$-function}, which plays the role of the generating function of the Hodge numbers. In the cases considered here it depends only on the product $t=uv$ of its two variables, and we regard it as a rational function $\Estr(V/G)$ of $t$: if $V/G$ has a crepant resolution $Y$, then $\Estr(V/G)$ is the $E$-polynomial of $Y$. In general, however, $\Estr(V/G)$ need not be a polynomial.

Let $\WW$ be the list containing one weight for each pair $\pm\beta$ of nonzero weights of $V$, with multiplicities, and let $\Ph$ be the set of positive roots. Satriano and Usatine~\cite[Theorem~1.16]{SU26} proved that, if $G\subset\SL(V)$ and $V$ is \emph{generic} (that is, outside a closed subset of codimension at least $2$ the orbits of $G$ are closed and the stabilizers are trivial), so that $V/G$ is Gorenstein, then
\[
\Estr(V/G)=\frac{t^{\,\dim V-|\Ph|-|\WW|}}{|W|}\sum_{w\in W}\frac{\widetilde{\mathcal M}_w(t)}{\Delta_w(t)},
\]
where $\widetilde{\mathcal M}_w(t)$ is a specialization of the multivariate arithmetic Tutte polynomial of~\cite{BM14} for the image of the list $\WW\sqcup\Ph$ in $M/(w-1)M$. Thus $\Estr(V/G)$ is an average over $W$ of polynomials of Tutte type divided by characteristic polynomials, which is the shape of the character in \cref{main:A}. In fact, the sum above can be rewritten as $\sum_w\det(w)\,P^\rho_w(t)/\Delta_w(t)$, where $P^\rho_w(t)/\Delta_w(t)$ is the right-hand side of \cref{main:A} for $X=\WW$ and $c=\rho$; we do not prove this here, and the details will appear elsewhere. Granting this identity, \cref{main:A} says that, when no proper face of $Z_{\WW}$ parallel to $\varepsilon$ contains a point of $\rho+M$, the function $t^{\,|\Ph|+|\WW|-\dim V}\Estr(V/G)$ is the graded multiplicity of the sign character $\det$ in $\DM_\rho(\WW)$. In particular, it is a polynomial with non-negative integer coefficients, each of which acquires a representation-theoretic meaning. This condition on the zonotope is the one under which Špenko and Van den Bergh construct a non-commutative crepant resolution of $V/G$~\cite{SVdB17}, in the corrected form stated in~\cite{SU26} (see \cref{rem:SU}). When the condition fails, \cref{main:B} then describes the poles that may appear.

Two examples illustrate this dictionary; in both of them the stringy $E$-function has been computed directly from~\cite[Theorem~1.9]{SU26}, independently of the identity above. For $G=\SL_2$ and $V=(\Cc^2)^{\oplus5}$ one has $\Estr(V/G)=t^5(t^2+1)$, and $t+t^3$ is the graded multiplicity of the sign character computed in \cref{ex:A}. For $G=\PGL_3$ acting by simultaneous conjugation on pairs of traceless $3\times3$ matrices, $\Estr(V/G)=t^7\bigl(t+\frac1{t^2+t+1}\bigr)$; here the first summand is the graded multiplicity of the trivial character in the Dahmen--Micchelli space of \cref{ex:B}, and the second is the contribution of the six vertices of the hexagon in that example. (The passage from the sign character to the trivial one is explained by \cref{prop:twomult}, because $V$ contains the adjoint representation.)

\subsection{Related work}\label{sub:related}
The results of \cref{dmsec,twosec} are connected to several lines of research.

\emph{Zonotopal algebra.} The central, external and internal zonotopal algebras of a list were introduced by Postnikov, Shapiro and Shapiro~\cite{PSS99}, by Ardila and Postnikov~\cite{AP10} and by Holtz and Ron~\cite{HR11}. For unimodular lists, Holtz and Ron related them to the lattice points of the generic zonotope (their Theorem~3.9) and of the closed zonotope (Theorem~4.11). Berget~\cite{Ber10}, using a lemma of Orlik and Terao, decomposed the external algebra according to the flats and found the Tutte polynomial $T_X(1+x,y)$. These are the precedents, in the unimodular case, of the definition of $M^W_X$ and of \cref{main:C}(3); neither paper considers group actions or torsion. Lenz~\cite{LenzA} extended the central and internal zonotopal algebras to the arithmetic case, without group actions. Reineke, Rhoades and Tewari~\cite{RRT} obtained the central, external and internal zonotopal algebras of a graph from the method of orbit harmonics applied to the lattice points of a zonotope, equivariantly for the automorphisms of the graph: their central case is \cref{prop:t1}(1) for graphs, and their external case corresponds to \cref{main:C}(3). Berget~\cite{Ber} studied the internal zonotopal algebra of the Gale dual of the reflection arrangement of $G(m,1,n)$ as a representation of this group; his main result concerns the top degree. Crowley and Proudfoot~\cite{CP}, and with Dorpalen-Barry and Henriques~\cite{CDHP}, study the geometry of zonotopal algebras, equivariantly for the automorphisms of the arrangement; in particular they describe the space $D(Y)$ of \cref{sub:space} as the dual of a reduced Stanley--Reisner ring. They give no formula for its character and do not treat torsion. Crowley and Partida~\cite{CPa26} study graded counts of the lattice points in the multiples of a unimodular zonotope, without group actions.

\emph{Complete graphs.} Letellier and Rodriguez Villegas~\cite{LRV} study the same algebras for complete graphs with multiple edges, with the action of the symmetric group, and relate them to the tensor powers of the Steinberg character (\cref{typeAsec}).

\emph{Lattice points of zonotopes as representations.} Mauri, Migliorini and Pagaria~\cite[Theorem~6.4]{MMP}, in their work on Hitchin systems, consider the permutation representation on the \emph{interior} lattice points of a graphical zonotope translated by an arbitrary invariant vector $\omega$, and compare it with the one for $\omega=0$: the difference is a sum over the flats that are not $\omega$-integral, with signs and induction from stabilizers. Signs and general cosets are therefore already present there, for $t=1$ and for graphs. Equivariant Ehrhart theory was introduced by Stapledon~\cite{St11}, and further developed in~\cite{St23,DD23}; see~\cite{ASV,ASuV} for the permutahedron and Elia, Kim and Supina~\cite{EKS} for graphical zonotopes. For $t=1$ our results give statements of this kind for all zonotopes with a group of symmetries (\cref{sub:vol}).

\emph{Group actions on matroids and arrangements.} Representations of a group of automorphisms on the homology of the independence complex of the dual matroid, the complex whose Stanley--Reisner ring is used in the proof of \cref{lem:local}, are described in~\cite{MPe21}. Uchiumi and Yoshinaga~\cite{UY} and Uchiumi~\cite{Uch1,Uch2} study the permutation character on the $q$-torsion points of a torus and on the complement of an arrangement modulo $q$ (\cref{candsec}). Delucchi and Riedel~\cite{DR} define Tutte polynomials for group actions on semimatroids; their main examples are \emph{translative} actions, such as that of the lattice on the periodic arrangement covering a toric arrangement, from which one recovers the arithmetic Tutte polynomial rather than an equivariant version of it. For such actions, D'Al\`i and Delucchi~\cite{DD21} relate the invariants of the Stanley--Reisner ring to the Tutte polynomial of the action. The \emph{equivariant Tutte polynomial} of~\cite{BDMSW} is equivariant with respect to an algebraic torus, not to a finite group of symmetries.

\emph{Index theory and $K$-theory.} De Concini, Procesi and Vergne~\cite{DPV1,DPV} identified $\DM(X)$ with an equivariant $K$-theory group through the index of transversally elliptic operators, and Cavazzani and the author~\cite{CM} realized its dual as the equivariant $K$-theory of a compactification.

\emph{Stringy invariants.} Satriano and Usatine~\cite[\S8]{SU26} already use, for $t=1$, the action of $W$ on the set $\Sc\rho$, the count of fixed points and of free orbits (proof of their Proposition~8.4), and the condition $(\rho+M)\cap M_\R^w\ne\varnothing$ (their Theorem~1.13). The space $\DM(X)$, the variable $t$, an equivariant Tutte polynomial and cosets other than $\rho+M$ do not appear there.

To the best of our knowledge, the following are new with respect to these works: the trace formulas of \cref{thm:trace,thm:char}, even in the unimodular case (for complete graphs, the characters are also determined by the results of~\cite{LRV} and by the character theory of $\GL_n(\mathbb F_q)$); the exact formula of \cref{main:B}; and the definition of $M^W_X$ together with \cref{main:C} for non-unimodular lists and for arbitrary cosets.

\subsection{Organization}
\Cref{prelim} collects notation and background, including the hypothesis on the faces of the zonotope. \Cref{dmsec} proves the formulas for the character and ends with an example in rank one (\cref{ex:A}), which may be read first. \Cref{candsec} discusses an equivariant version of the multivariate arithmetic Tutte polynomial, and explains why it does not yield one of the arithmetic Tutte polynomial. \Cref{twosec} defines $M^W_X$ and proves \cref{main:B,main:C}; it also contains an example in rank two (\cref{ex:B}), a discussion of the hypothesis, and the equivariant volumes. Finally, \cref{typeAsec} is devoted to type $A$.

\section{Preliminaries}\label{prelim}
In this section we fix the notation and recall some known facts. The only statements for which we give a proof are the elementary \cref{lem:eps,lem:P,lem:facecrit}.

\subsection{The data}\label{sub:data}
Let $M\cong\Z^r$ be a lattice of rank $r$, let $N=\Hom(M,\Z)$ be its dual, and put $M_\R=M\otimes\R$, $N_\R=N\otimes\R$. The value of $x\in N_\R$ on $\lambda\in M_\R$ is written $\langle x,\lambda\rangle$ or $\lambda(x)$. The compact torus is $\T=N_\R/N=\Hom(M,\R/\Z)$: for $x\in\T$ and $\lambda\in M$ the value $\lambda(x)$ lies in $\R/\Z$.

Let $W\subset\GL(M)$ be a finite group. It also acts on $N_\R$ and on $\T$, in such a way that $\lambda(wx)=(w^{-1}\lambda)(x)$, and $\det(w)=\pm1$ denotes the determinant of $w$ on $M_\R$.

\emph{The main example.} The case of main interest is that in which $M$ is the character lattice of a maximal torus $T$ of a connected complex reductive group $G$ and $W$ is the Weyl group; in combinatorial terms, $M$ is the lattice of a root datum and $W$ is generated by the reflections in the roots. In this case $\Ph\subset M$ is a set of positive roots and $\rho$ is their half-sum. One has $2\rho\in M$, and $w\rho-\rho\in M$ for every $w\in W$: since $w$ permutes the roots, $\rho-w\rho$ is the sum of the positive roots $\alpha$ such that $w^{-1}\alpha$ is negative.

\emph{The list.} A \emph{list} is a finite multiset. Sublists, unions and differences are taken with multiplicities, and if $U$ is a subspace of $M_\R$ we denote by $X\cap U$ the sublist of all the elements of $X$ that lie in $U$. We write lists between braces, with exponents for repetitions: $\{1^n\}$ consists of $n$ copies of $1$. Throughout the paper, $X$ is a list of nonzero elements of $M$ which spans $M_\R$ and is \emph{stable under $W$ up to signs}: for every $a\in M$ and every $w\in W$, the number of elements of $X$ equal to $a$ or to $-a$ is the same as the number of those equal to $wa$ or to $-wa$. In the main example, lists of this kind come from the representations $V$ of $G$ that are \emph{symmetric}, that is, such that the weights $\beta$ and $-\beta$ have the same multiplicity (the \emph{weights} of $V$ are the characters of $T$ occurring in $V$; they form a multiset in $M$ which is stable under $W$). One takes $X=\WW$, the list consisting of one weight for each pair $\pm\beta$ of nonzero weights of $V$, with multiplicities.

The following dictionary may be useful.
\begin{center}\small
\begin{tabular}{@{}ll@{}}
\toprule
in this paper & in the main example\\
\midrule
lattice $M$, torus $\T$ & character lattice of $T\subset G$, compact form of $T$\\
finite group $W$ & Weyl group\\
list $X$ & $\WW$: the nonzero weights of $V$, up to sign\\
coset $c+M$ & $\rho+M$ (\cref{sub:motivation}); $\rho+\varpi+M$ for twisted resolutions (\cref{sub:shift})\\
vector $\varepsilon\in M_\R^W$ & real combination of characters of $G$; it is $0$ if $G$ is semisimple\\
\bottomrule
\end{tabular}
\end{center}

\smallskip
\noindent Unless otherwise stated, $W$ is an arbitrary finite subgroup of $\GL(M)$ preserving $X$ up to signs; whenever a result requires $W$ to be a Weyl group, as in the main example, this is stated explicitly.

\subsection{Cosets}\label{sub:cosets}
We fix $c\in M_\R$ such that $wc-c\in M$ for every $w\in W$; this means that the coset $c+M$ is stable under $W$. No further condition is imposed on $c$; in particular, $2c$ need not lie in $M$. The basic cases are $c=0$ and, in the main example, $c=\rho$. If $\rho\in M$, for instance if $G$ is semisimple and simply connected, so that $M$ is the weight lattice, they give the same coset. Further examples are the following. For $\PGL_n$, where $M$ is the root lattice of type $A_{n-1}$, $c$ can be any weight, and there are $n$ cosets, of which at most two satisfy $2c\in M$. For $\GL_n$, where $M=\Z^n$, every stable coset contains a vector fixed by $W$: the stable cosets are those of the vectors $c\in M_\R^W$. For every list $X$ as in \cref{sub:data}, the coset of $c=\frac12\sum_{a\in X}a$ is stable under $W$, because $w\bigl(\frac12\sum_{a\in X}a\bigr)=\frac12\sum_{a\in X}\pm a$ differs from $\frac12\sum_{a\in X}a$ by an element of $\langle X\rangle_\Z$.

\emph{Convention.} The dependence on $c$ is indicated by an index, as in $\DM_c(X)$; it is understood in the notation $\mt_w(C)$, $\kappa_C$ of \cref{sub:trace} and in the notation $\DM_F$, $\FF$, $M^W_X$ of \cref{twosec}.

\subsection{Lists of vectors}\label{sub:lists}
Let $A\subset X$ be a sublist. We write $\langle A\rangle_\Z$ and $\langle A\rangle_\R$ for the subgroup and the subspace generated by $A$, and $\rk A=\dim\langle A\rangle_\R$; ``$A$ spans'', with no further specification, means that $A$ spans $M_\R$. Let $m(A)$ be the index of $\langle A\rangle_\Z$ in $M\cap\langle A\rangle_\R$. For $x\in\T$ we also put
\[
H_A=\{x\in\T: a(x)=0\ \text{for every }a\in A\},\qquad X_x=\{a\in X: a(x)=0\},\qquad h_X(x)=|X_x|.
\]
If $A$ spans, $H_A$ is finite and has $m(A)$ elements~\cite[Lemma~5.4]{Mo12}. The subgroups $H_a$, $a\in X$, form the \emph{toric arrangement} defined by $X$ (in its compact form), and $h_X(x)$ is the number of its members that contain $x$; for the combinatorics, geometry and topology of toric arrangements see~\cite{Mo12,DM13,Mo12b,MS11,MP22}.

A \emph{flat} of $X$ is a sublist $F=X\cap U$, where $U$ is a subspace spanned by elements of $X$; $U$ is determined by $F$ and is denoted by $U_F$. The cases $U=0$, with $F=\varnothing$, and $F=X$ are included. A \emph{cocircuit} of $X$ is a sublist $X\setminus F$, with $F$ a flat of rank $r-1$; that is, a minimal set of elements that must be removed from $X$ so that it no longer spans $M_\R$. The same definitions apply to every list $Y$, with respect to the space that it spans.

The \emph{arithmetic Tutte polynomial} is~\cite{Mo12,DM13}
\[
M_X(x,y)=\sum_{A\subset X}m(A)\,(x-1)^{r-\rk A}(y-1)^{|A|-\rk A}.
\]
For an arbitrary list $Y$ we put $Z_Y=\frac12\sum_{a\in Y}[-a,a]$ (Minkowski sum). The \emph{zonotope} $Z_X$ is stable under $W$. Its volume, normalized with respect to $M$, is $M_X(1,1)$; the number of points of $M$ in its translate $\sum_{a\in X}[0,a]$ is $M_X(2,1)$~\cite[Propositions~2.2 and~4.5]{Mo12}, and more generally the Ehrhart polynomial of this translate is a specialization of $M_X$~\cite{DM12}.

\subsection{Fixed loci}\label{sub:fixed}
Let $w\in W$. A superscript $w$ denotes fixed points, as in $M^w$, $M_\R^w$ and $\T^w$. The character group of $\T^w$ is $M_w=M/(w-1)M$, which may have torsion; $\pi_w\colon M\to M_w$ is the projection, and $r_w$ is the rank of $M_w$, which equals the dimension of $\T^w$ and of $M_\R^w$. We put
\begin{equation}\label{eq:Delta}
\Delta_w(t)=\det(t-w\,|\,M_\R/M_\R^w),\qquad\text{that is,}\qquad \det(t-w\,|\,M_\R)=(t-1)^{r_w}\Delta_w(t).
\end{equation}
For example $\Delta_1=1$, and $\Delta_w=t+1$ if $w$ is a reflection. For $B\subset X$ let $\rk\pi_w(B)$ be the rank of the subgroup $\langle\pi_w(B)\rangle_\Z$ of $M_w$, and let $m_w(B)$ be the order of the torsion subgroup of $M_w/\langle\pi_w(B)\rangle_\Z$. The set $\T^w\cap H_B$ is the Pontryagin dual of the group $M_w/\langle\pi_w(B)\rangle_\Z$: it is a union of $m_w(B)$ tori of dimension $r_w-\rk\pi_w(B)$. The arithmetic Tutte polynomial of the list $\pi_w(X)$ in $M_w$ is, by the definition of~\cite{DM13} for lists in a finitely generated abelian group,
\[
M_{\pi_w(X)}(x,y)=\sum_{B\subset X}m_w(B)\,(x-1)^{r_w-\rk\pi_w(B)}(y-1)^{|B|-\rk\pi_w(B)} .
\]
The collection of the groups $M_w/\langle\pi_w(B)\rangle_\Z$, $B\subset X$, is the matroid over $\Z$ of the list $\pi_w(X)$, in the sense of~\cite{FM16}.

We denote by $\chi$ the Euler characteristic with compact support of definable sets: it is additive, and multiplicative in definable fibrations~\cite[Ch.~4, \S2]{vdD}. Compact tori of positive dimension have $\chi=0$, and a finite set has $\chi$ equal to its number of elements. If $f$ is a function that takes finitely many values, in $\Cc$ or in $\Cc[t]$, each of them on a definable set, we put $\int f\,d\chi=\sum_kk\,\chi(\{f=k\})$, where $k$ ranges over the values of $f$.

\subsection{The character \texorpdfstring{$\zeta^c_w$}{zeta} and the polynomials \texorpdfstring{$P^c_w$}{P}}\label{sub:eps}
For $x\in\T^w$ we put $\zeta^c_w(x)=e^{2\pi i(w^{-1}c-c)(x)}$; this makes sense because $w^{-1}c-c\in M$. For $c=0$ it is identically $1$.

\begin{lemma}\label{lem:eps}
For every $w\in W$, $\zeta^c_w$ is a character of $\T^w$ of finite order, trivial on the identity component; it depends only on the coset $c+M$. Its values are roots of unity, and they are $\pm1$ if $2c\in M$, in particular for $c=\rho$. It is identically $1$ if and only if $(c+M)\cap M_\R^w\ne\varnothing$; in particular if $c\in M$.
\end{lemma}
\begin{proof}
Let $\tilde x\in N_\R$ be a lift of $x\in\T^w$, so that $w\tilde x=\tilde x+n$ with $n\in N$. Then $\langle\tilde x,w^{-1}c-c\rangle=\langle w\tilde x-\tilde x,c\rangle=\langle n,c\rangle$, whose class in $\R/\Z$ is $(w^{-1}c-c)(x)$. If $x$ lies in the identity component one can choose $\tilde x\in N_\R^w$, that is, $n=0$, and $\zeta^c_w(x)=1$. Hence $\zeta^c_w$ factors through the finite group of components of $\T^w$, and has finite order. If $2c\in M$ then $\langle n,c\rangle\in\frac12\Z$, and the values are $\pm1$. If $c$ is replaced by $c+m$, $m\in M$, the exponent changes by $\langle n,m\rangle\in\Z$. For the last part: $\T^w$ is the annihilator of $(w-1)M$, so $\zeta^c_w\equiv1$ if and only if $w^{-1}c-c\in(w-1)M$. Since $(w^{-1}-1)c-(1-w)c=(w^{-1}-1)(1-w)c\in(w-1)M$, this is equivalent to $(w-1)c=(w-1)m$ for some $m\in M$, that is, to $c-m\in M_\R^w$.
\end{proof}

\begin{remark}\label{rem:sc}
In the main example with $c=\rho$, one has $\zeta^\rho_w\equiv1$ for every $w\in W$ as soon as there is $\rho'\in M$ with $\langle\alpha^\vee,\rho'\rangle=1$ for every simple coroot $\alpha^\vee$: then $\rho-\rho'$ is fixed by $W$, and it lies in $(\rho+M)\cap M_\R^w$. This happens, for instance, when the derived group of $G$ is simply connected.
\end{remark}

We then put
\begin{equation}\label{eq:P}
P^c_w(t)=\frac1{(t-1)^{r_w}}\int_{\T^w}\zeta^c_w\,t^{\,h_X}\,d\chi ,\quad\text{so that}\quad \frac{P^c_w(t)}{\Delta_w(t)}=\frac1{\det(t-w\,|\,M_\R)}\int_{\T^w}\zeta^c_w\,t^{\,h_X}\,d\chi .
\end{equation}

\begin{lemma}\label{lem:P}
For every $w\in W$,
\begin{equation}\label{eq:expand}
\int_{\T^w}\zeta^c_w\,t^{\,h_X}\,d\chi=\sum_{\substack{B\subset X\\ \T^w\cap H_B\text{ finite}}}(t-1)^{|B|}\sum_{x\in\T^w\cap H_B}\zeta^c_w(x).
\end{equation}
Consequently $P^c_w$ is a polynomial in $t$ with integer coefficients, and if $\zeta^c_w\equiv1$, in particular if $c=0$, it is equal to $M_{\pi_w(X)}(1,t)$.
\end{lemma}
\begin{proof}
One has $t^{h_X(x)}=\sum_{B\subset X_x}(t-1)^{|B|}$, hence the integral is the sum of $(t-1)^{|B|}\int_{\T^w\cap H_B}\zeta^c_w\,d\chi$ over all $B\subset X$. By \cref{lem:eps} the function $\zeta^c_w$ is constant on every component of $\T^w\cap H_B$, so the last integral vanishes if $\T^w\cap H_B$ has positive dimension, and it is the sum of the values of $\zeta^c_w$ if $\T^w\cap H_B$ is finite: this is \eqref{eq:expand}. The set $\T^w\cap H_B$ is finite if and only if $\rk\pi_w(B)=r_w$, which implies $|B|\ge r_w$. In this case the inner sum is the sum of the values of a character on a finite group with $m_w(B)$ elements, hence it is $m_w(B)$ or $0$. The remaining statements follow, the last one from the definition of $M_{\pi_w(X)}$.
\end{proof}

\subsection{The faces of the zonotope and the hypothesis}\label{sub:hyp}
For $\nu\in N_\R$ let $Z_X(\nu)$ be the face of $Z_X$ on which $\nu$ is maximal. Since the maximum of $\nu$ on a segment $[-\frac a2,\frac a2]$ with $\nu(a)\ne0$ is attained only at $\frac12\sgn(\nu(a))\,a$, one has
\begin{equation}\label{eq:face}
Z_X(\nu)=\delta_\nu+Z_{X\cap\nu^\perp},\qquad \delta_\nu=\tfrac12\sum_{a\in X,\ \nu(a)\ne0}\sgn(\nu(a))\,a ,
\end{equation}
where $\nu^\perp=\{\lambda\in M_\R:\nu(\lambda)=0\}$. Faces are always meant to be closed; $Z_X(\nu)$ is \emph{proper} if $\nu\ne0$. The space of directions of $Z_X(\nu)$ is $\langle X\cap\nu^\perp\rangle_\R$, that is, the space $U_F$ of a flat $F$; every flat $F\ne X$ is obtained in this way, by choosing $\nu$ which vanishes on $U_F$ and does not vanish on the elements of $X\setminus F$. A face is \emph{parallel} to a vector $\varepsilon\in M_\R$ if its space of directions contains $\varepsilon$.

The following criterion will be used several times. It shows in particular that, among the faces with a given space of directions, either all of them contain points of $c+M$ or none does.

\begin{lemma}\label{lem:facecrit}
Let $F\ne X$ be a flat, and let $\nu\in N_\R$ vanish on $U_F$ and not on the elements of $X\setminus F$. The following are equivalent:
\begin{enumerate}
\item the face $Z_X(\nu)$ contains a point of $c+M$;
\item $c+\delta_\nu\in M+U_F$;
\item the coset $c+\frac12\sum_{a\in X\setminus F}a+M$ meets $U_F$.
\end{enumerate}
\end{lemma}
\begin{proof}
The vectors $\delta_\nu$, $-\delta_\nu$ and $\frac12\sum_{a\in X\setminus F}a$ are congruent to each other modulo $M$, because they differ by sums of elements of $\pm X$. Hence (2) and (3) are equivalent, and both are equivalent to $c-\delta_\nu\in M+U_F$. If $Z_X(\nu)$ contains a point $s\in c+M$, then $s-\delta_\nu\in Z_F\subset U_F$ by \eqref{eq:face}, and $c-\delta_\nu\in M+U_F$. Conversely, the translates of $Z_F$ by the elements of $\langle F\rangle_\Z$ cover $U_F$: one writes a vector of $U_F$ as a real combination of the elements of $F$, and subtracts from each coefficient an integer so that it lies in $[-\frac12,\frac12]$. If $c-\delta_\nu\in M+U_F$, we can therefore write $c-\delta_\nu=m+m'+z$ with $m\in M$, $m'\in\langle F\rangle_\Z$ and $z\in Z_F$, and the point $c-m-m'=\delta_\nu+z$ lies in $c+M$ and in $Z_X(\nu)$.
\end{proof}

\begin{definition}\label{hyp}
Let $\varepsilon\in M_\R$ be a vector invariant under $W$, possibly zero. We say that the hypothesis $\Hc c$ holds if
\begin{center}
no proper face of $Z_X$ parallel to $\varepsilon$ contains points of $c+M$.
\end{center}
We also put
\[
\Sc c=\{s\in(c+M)\cap Z_X:\ s-u\varepsilon\in Z_X\ \text{for every sufficiently small }u>0\}.
\]
\end{definition}

Since $Z_X$ is closed and only finitely many points of $c+M$ lie near it, $\Sc c$ is the set of the points of $c+M$ in the translate $Z_X+u\varepsilon$, for every sufficiently small $u>0$. For $\varepsilon=0$ the hypothesis says that no point of $c+M$ lies on the boundary of $Z_X$, and $\Sc[0]c$ is all of $(c+M)\cap Z_X$. This is the strongest of the hypotheses $\Hc c$; the weakest one is obtained for $\varepsilon$ generic in $M_\R^W$, and concerns only the faces whose space of directions contains $M_\R^W$. If $M_\R^W=0$, as happens in the main example when $G$ is semisimple, $\varepsilon=0$ is the only possible choice. Here is a minimal example with $\varepsilon\ne0$: let $M=\Z$, $W=\{1\}$, $X=\{1^n\}$ and $\varepsilon=1$. The proper faces of $Z_X=[-\frac n2,\frac n2]$ are its two endpoints, which are not parallel to $\varepsilon$, so that $\Hc[1]c$ holds for every $c$, and $\Sc[1]c$ is the set of the points of $c+\Z$ in the half-open interval $(-\frac n2,\frac n2]$. When $\Hc c$ holds, the set $\Sc c$ depends on $\varepsilon$, but the representation of $W$ that it defines does not (\cref{prop:t1}).

\begin{remark}[Comparison with the literature on non-commutative resolutions]\label{rem:SU}
This remark is intended for readers familiar with~\cite{SVdB17,SU26}, and it is not used in the sequel. In the main example, for $c=\rho$ and $X=\WW$, $\Hc\rho$ is the hypothesis of~\cite[Theorem~1.19]{SU26}. That theorem concerns the generic \emph{quasi-symmetric} representations, in which the weights on each line through the origin have sum zero, and it relies on the theorem of Špenko and Van den Bergh~\cite[Theorem~1.6.4]{SVdB17} on the existence of non-commutative crepant resolutions of $V/G$, with a corrected condition~\cite{Err}. To state this condition, let $\beta_i$ be the weights of $V$ and put
\[
\Sigma=\Bigl\{\sum_ia_i\beta_i:\ -1<a_i\le0\Bigr\},\qquad \overline\Sigma_\varepsilon=\bigcup_{u>0}\overline\Sigma\cap(u\varepsilon+\overline\Sigma),\qquad \overline\Sigma_{\pm\varepsilon}=\overline\Sigma_\varepsilon\cap\overline\Sigma_{-\varepsilon},
\]
where $\overline\Sigma$ is the closure of $\Sigma$. The corrected condition, equation~(2) of~\cite{SU26}, requires in our case that $\rho+M$ does not meet the closure of the set $\frac12\bigl(\overline\Sigma_{\pm\varepsilon}\setminus\Sigma\bigr)$. For $V$ symmetric one has $\frac12\overline\Sigma=Z_X$, and $\frac12(\overline\Sigma_{\pm\varepsilon}\setminus\Sigma)$ is the union of the relative interiors of the proper faces parallel to $\varepsilon$; its closure is the union of the closed faces. The condition is therefore $\Hc\rho$, and $\Sc\rho$ is the set denoted by $\mathcal S_\varepsilon$ in the proof of~\cite[Proposition~8.4]{SU26}. The closure, which was missing in the original theorem, is essential: see~\cite[Theorem~1.18 and \S1.8]{SU26}. In this paper only the part of the hypothesis that concerns the faces is used, not the genericity of $V$.
\end{remark}

\section{Dahmen--Micchelli spaces as graded representations of \texorpdfstring{$W$}{W}}\label{dmsec}
In this section we compute the graded character of $\DM_c(X)$. The theorem of Dahmen and Micchelli and the notion of cograde, recalled in \cref{sub:space}, are known; the other results of this section are new.

\subsection{The space, the cograde and the action of \texorpdfstring{$W$}{W}}\label{sub:space}
\emph{The space.} For $a\in M$ and $f\colon c+M\to\Cc$ we put $\nabla_af(\lambda)=f(\lambda)-f(\lambda-a)$, and for a list $A$ we put $\nabla_A=\prod_{a\in A}\nabla_a$. The \emph{Dahmen--Micchelli space} $\DM_c(X)$ is the space of the functions $f\colon c+M\to\Cc$ such that $\nabla_Af=0$ for every cocircuit $A$ of $X$.

For a list $Y$ that spans $M_\R$, let $D(Y)$ be the space of the polynomials $\varphi$ on $M_\R$ such that $\partial_A\varphi=0$ for every cocircuit $A$ of $Y$, where $\partial_A=\prod_{a\in A}\partial_a$ and $\partial_a$ is the derivative in the direction $a$; its Hilbert series is $q^{\,|Y|-r}\,T_Y(1,q^{-1})$, where $T_Y$ is the ordinary Tutte polynomial~\cite[\S3]{HR11}, and in particular its top degree is $|Y|-r$. Let $P(X)$ be the finite set of the points $p\in\T$ for which $X_p$ spans $M_\R$. By the theorem of Dahmen and Micchelli~\cite{DaMi85,DaMi88}, in the form given in~\cite[Formula~16.1]{DCP11} and~\cite[Theorem~6.2]{Mo12},
\begin{equation}\label{eq:DMdec}
\DM_c(X)=\bigoplus_{p\in P(X)}e_p\,D(X_p),\qquad (e_p\varphi)(\lambda)=e^{2\pi i\langle p,\lambda-c\rangle}\varphi(\lambda).
\end{equation}
The results quoted concern the case $c=0$, and the general case follows by translation: the map that sends $g$ to the function $\lambda\mapsto g(\lambda-c)$ is an isomorphism of $\DM_0(X)$ onto $\DM_c(X)$, and the spaces $D(X_p)$ are stable under translations. This isomorphism is in general not compatible with the action of $W$. For $X=\Ph$ and $M$ the weight lattice, the points of $P(X)$ are the zero-dimensional layers of the toric arrangement defined by the root system, which are described and counted in~\cite{Mo08} by means of the affine Dynkin diagram; the arithmetic Tutte polynomials of the classical root systems are computed in~\cite{ACH15}.

\emph{The cograde.} The \emph{cograde} of $e_p\varphi$, with $\varphi\in D(X_p)$ homogeneous of degree $d$, is $|X_p|-r-d$: it is the distance from the top degree of $D(X_p)$, measured in each summand. In other words, the part of cograde $k$ is
\[
\DM_c(X)_k=\bigoplus_{p\in P(X)}e_p\,D(X_p)_{|X_p|-r-k},
\]
where $D(X_p)_d$ is the homogeneous part of degree $d$. Then $\sum_kt^k\dim\DM_c(X)_k=M_X(1,t)$ for every $c$~\cite[Theorem~6.3]{Mo12}. We take this opportunity to make explicit that the grading in the theorem just quoted is the one by cograde, a convention that is not spelled out there: for $X=\{\alpha,\beta,\alpha+\beta\}$ the space has dimension $1$ in degree $0$ and $2$ in degree $1$, and $M_X(1,t)=2+t$. The same grading arises by duality: Lenz~\cite{LenzA} constructs a space of differential operators with periodic coefficients, dual to $\DM(X)$ (his Theorem~7.2), in which the part of cograde $k$ corresponds to the polynomial degree $|X|-r-k$ (his Theorem~6.4). The graded dimension does not depend on the coset; the action of $W$ does. If $P(X)=\{0\}$, for instance in the unimodular case, the cograde is $|X|-r$ minus the degree.

For a representation $E=\bigoplus_kE_k$ graded by cograde we write $\tr(w\,|\,E)(t)=\sum_kt^k\,\tr(w\,|\,E_k)$. In particular, for a list $Y$ that spans $M_\R$, $\tr(w\,|\,D(Y))(t)=\sum_dt^{|Y|-r-d}\,\tr(w\,|\,D(Y)_d)$.

\emph{The action of $W$.} The group $W$ acts on functions by $(wf)(\lambda)=f(w^{-1}\lambda)$ and preserves $\DM_c(X)$, because $\nabla_{-a}$ and $\nabla_a$ differ by a sign and a translation. One has $(e_p\varphi)(w^{-1}\lambda)=e^{2\pi i\langle wp,\lambda-wc\rangle}(w\varphi)(\lambda)$ and $\langle wp,c-wc\rangle=\langle p,w^{-1}c-c\rangle$, hence
\[
w(e_p\varphi)=e^{2\pi i(w^{-1}c-c)(p)}\,e_{wp}\,(w\varphi)\qquad\text{for every }p\in P(X).
\]
Thus $w$ sends the summand of $p$ to that of $wp$, preserving the cograde, and if $wp=p$ the factor is $\zeta^c_w(p)$. Therefore
\begin{equation}\label{eq:trloc}
\tr\bigl(w\,|\,\DM_c(X)\bigr)(t)=\sum_{p\in P(X),\ wp=p}\zeta^c_w(p)\,\tr\bigl(w\,|\,D(X_p)\bigr)(t).
\end{equation}

\subsection{The local trace}\label{sub:local}
\emph{The orbits of $w$.} Let $w$ be an automorphism of $M$ of finite order and let $Y$ be a list stable under $w$ up to signs. We fix a bijection $a\mapsto a'$ of $Y$ and signs $\sigma_a$ with $wa=\sigma_aa'$. For every orbit $O$ of the bijection let $l_O$ be its length and $s_O=\prod_{a\in O}\sigma_a$ its \emph{sign}: for $a\in O$ one has $w^{l_O}a=s_Oa$. A sublist is \emph{$w$-stable} if it is a union of orbits.

If $Y$ has repeated elements, or contains both $a$ and $-a$, the bijection is not unique, and the orbits, the numbers $l_O$ and $s_O$ and the notion of $w$-stable sublist depend on it. All the statements below hold for every choice, because the proofs do not use any special property of the bijection; the individual terms of the sums depend on the choice, the sums do not. Two facts are independent of the choice, and will be used without further comment. First, if $U\subset M_\R$ is a subspace with $wU=U$, then $Y\cap U$ is a union of orbits; the same is true of $Y_x$ for $x\in\T^w$, because $(wa)(x)=a(w^{-1}x)=a(x)$. Second, if $Y'$ is a $w$-stable sublist of $Y$, the product $\prod_{O\subset Y'}s_O$ is the sign with which $w$ acts on the element $\prod_{a\in Y'}a$ of $\mathrm{Sym}(M_\R)$. For each $w$ we fix the bijection on $X$ once and for all, and on the sublists $X_x$, $x\in\T^w$, and $X\cap U$ we use its restriction.

\begin{lemma}[Local trace]\label{lem:local}
Let $Y$ be a list of $n$ elements which spans $M_\R$ and is stable under $w$ up to signs. Then
\begin{equation}\label{eq:local}
\det(t-w\,|\,M_\R)\cdot\tr\bigl(w\,|\,D(Y)\bigr)(t)=\sum_{\substack{C\subset Y\ w\text{-stable}\\ C\text{ spans }M_\R}}\ \prod_{O\subset C}\bigl(t^{l_O}-s_O\bigr)\prod_{O\not\subset C}s_O .
\end{equation}
\end{lemma}
\begin{proof}
\emph{Step 1: duality.} Let $\mathcal A=\mathrm{Sym}(M_\R\otimes\Cc)$, regarded as the algebra of differential operators with constant coefficients, and let $J\subset\mathcal A$ be the ideal generated by the products $d_A=\prod_{a\in A}a$, with $A$ a cocircuit of $Y$. The pairing $(u,\varphi)\mapsto(u(\partial)\varphi)(0)$ is perfect degree by degree and invariant under $w$, and $D(Y)$ is the orthogonal of $J$. Hence $D(Y)_d$ is the dual of $(\mathcal A/J)_d$, and $\tr(w\,|\,D(Y)_d)=\tr(w^{-1}\,|\,(\mathcal A/J)_d)=\tr(w\,|\,(\mathcal A/J)_d)$, because $w$ has finite order and acts on a space defined over $\Qq$, so that these traces are rational.

\emph{Step 2: a presentation.} Let $R=\Cc[z_a:a\in Y]/I$, with $I$ generated by the monomials $\prod_{a\in A}z_a$, $A$ a cocircuit. It is the Stanley--Reisner ring of the complex $\Gamma$ whose faces are the sublists $E\subset Y$ such that $Y\setminus E$ spans $M_\R$, that is, the independent sets of the dual matroid. The homomorphism $z_a\mapsto a$ is surjective onto $\mathcal A$, and its kernel is generated by the space $\Theta$ of the linear forms $\sum_a\gamma_az_a$ with $\sum_a\gamma_aa=0$, of dimension $n-r$. Hence $\mathcal A/J\cong R/\Theta R$, a presentation which is well known: see~\cite[Theorem~4.5]{HS} and~\cite[\S1.1]{CP}.

\emph{Step 3: regularity.} The complex $\Gamma$ is a matroid complex, so $R$ is Cohen--Macaulay~\cite[\S III.3]{Sta96}, of dimension $n-r$. Moreover $\mathcal A/J$ is finite-dimensional: if $v\in N\otimes\Cc$, $v\ne0$, were a common zero of the $d_A$, the elements $a\in Y$ vanishing at $v$ would vanish on the real and on the imaginary part of $v$, which are not both zero; they would then lie in a hyperplane $H$ of $M_\R$ spanned by elements of $Y$, and $d_{Y\setminus H}(v)\ne0$. Therefore a basis of $\Theta$ is a system of parameters, hence, in a Cohen--Macaulay ring, a regular sequence, and the Koszul complex $R\otimes\Lambda^\bullet\Theta$ is a resolution of $R/\Theta R$~\cite[\S1.6 and \S2.1]{BrHe}.

\emph{Step 4: equivariance.} The automorphism $w$ acts on $\Cc[z_a]$ by $wz_a=\sigma_az_{a'}$, preserves $I$ and $\Theta$, and the presentation is equivariant. From the Koszul resolution, for the graded traces in the variable $q$ recording the degree,
\[
\tr(w\,|\,R/\Theta R)(q)=\tr(w\,|\,R)(q)\cdot\det(1-qw\,|\,\Theta),\qquad \det(1-qw\,|\,\Theta)=\frac{\prod_O(1-s_Oq^{l_O})}{\det(1-qw\,|\,M_\R)},
\]
because $\Theta\oplus(M_\R\otimes\Cc)\cong\Cc^Y$ as representations of $w$. In detail: in the Koszul complex the term $R\otimes\Lambda^i\Theta$ has its generators in degree $i$ and appears with the sign $(-1)^i$, and $\sum_i(-1)^iq^i\,\tr(w\,|\,\Lambda^i\Theta)=\det(1-qw\,|\,\Theta)$; this gives the first equality. For the second one uses the exact sequence $0\to\Theta\to\Cc^Y\to M_\R\otimes\Cc\to0$, where $\Cc^Y$ has the $z_a$ as a basis: on each orbit $O$ the element $w$ acts as a cyclic permutation of length $l_O$, with signs whose product is $s_O$, and $\det(1-qw)$ on that block is $1-s_Oq^{l_O}$.

\emph{Step 5: the trace on $R$.} A basis of $R$ is given by the monomials with support in $\Gamma$, which $w$ permutes up to signs. The fixed ones are those with exponents constant on the orbits, and $w$ acts on $(\prod_{a\in O}z_a)^k$ with the sign $s_O^k$. Hence
\[
\tr(w\,|\,R)(q)=\sum_{E\in\Gamma\ w\text{-stable}}\ \prod_{O\subset E}\frac{s_Oq^{l_O}}{1-s_Oq^{l_O}} .
\]

\emph{Step 6.} Multiplying the two formulas,
\[
\det(1-qw\,|\,M_\R)\cdot\tr(w\,|\,\mathcal A/J)(q)=\sum_{E\in\Gamma\ w\text{-stable}}\ \prod_{O\subset E}s_Oq^{l_O}\prod_{O\not\subset E}\bigl(1-s_Oq^{l_O}\bigr).
\]
Now put $q=t^{-1}$ and $C=Y\setminus E$, which spans $M_\R$ because $E\in\Gamma$. By Steps~1 and~2, $\tr(w\,|\,D(Y))(t)=t^{\,n-r}\,\tr(w\,|\,\mathcal A/J)(t^{-1})$, and $\det(1-t^{-1}w\,|\,M_\R)=t^{-r}\det(t-w\,|\,M_\R)$. Multiplying by $t^n=\prod_Ot^{l_O}$, every factor $s_Ot^{-l_O}$ becomes $s_O$ and every factor $1-s_Ot^{-l_O}$ becomes $t^{l_O}-s_O$: this is \eqref{eq:local}.
\end{proof}

\begin{example}\label{ex:localone}
Let $M=\Z$, $Y=\{1^n\}$ and $w=-1$. We take the identity as the bijection: there are $n$ orbits, with $l_O=1$ and $s_O=-1$, and a sublist spans if and only if it is nonempty. The right-hand side of \eqref{eq:local} is
\[
\sum_{k\ge1}\binom nk(t+1)^k(-1)^{n-k}=t^n-(-1)^n .
\]
On the other hand $D(Y)$ consists of the polynomials of degree less than $n$ in one variable $z$, and $w$ sends $z^j$, which has cograde $n-1-j$, to $(-1)^jz^j$; in accordance with \eqref{eq:local}, its trace is $\sum_{j<n}(-1)^jt^{\,n-1-j}=\frac{t^n-(-1)^n}{t+1}$.
\end{example}

\begin{remark}\label{rem:local}
For $w=1$, \eqref{eq:local} is the formula $(t-1)^r\,T_Y(1,t)=\sum_{C\text{ spans}}(t-1)^{|C|}$ for the ordinary Tutte polynomial $T_Y$. The technique (trace on the Stanley--Reisner ring and quotient by an invariant system of parameters) is the one used for the cohomology of toric varieties with the action of a finite group: Procesi~\cite{Pr}, Stembridge~\cite{Stem}, Dolgachev and Lunts~\cite{DL} for Weyl groups, Gui~\cite{Gui} for arbitrary complete simplicial fans. The representations of a group of automorphisms of a matroid on the homology of the complex $\Gamma$ are studied in~\cite{MPe21}.
\end{remark}

\subsection{The trace formula}\label{sub:trace}
\begin{theorem}[Trace formula]\label{thm:trace}
For $w\in W$ and $C\subset X$ $w$-stable with $\T^w\cap H_C$ finite, let
\[
\mt_w(C)=\sum_{p\in\T^w\cap H_C}\zeta^c_w(p)\prod_{O\subset X_p\setminus C}s_O\ \in\Z .
\]
Then
\begin{align}
\det(t-w\,|\,M_\R)\cdot\tr\bigl(w\,|\,\DM_c(X)\bigr)(t)&=\sum_{\substack{C\ w\text{-stable}\\ C\text{ spans }M_\R}}\mt_w(C)\prod_{O\subset C}\bigl(t^{l_O}-s_O\bigr),\label{eq:trDM}\\
\int_{\T^w}\zeta^c_w\,t^{\,h_X}\,d\chi&=\sum_{\substack{C\ w\text{-stable}\\ \T^w\cap H_C\text{ finite}}}\mt_w(C)\prod_{O\subset C}\bigl(t^{l_O}-s_O\bigr).\label{eq:intexp}
\end{align}
Moreover, either $\mt_w(C)=\pm|\T^w\cap H_C|$ or $\mt_w(C)=0$; the first case occurs if and only if
\begin{equation}\label{eq:kappa}
\kappa_C:=(w^{-1}c-c)+\sum_{O\not\subset C,\ s_O=-1}a_O\ \in\ \langle C\rangle_\Z+(w-1)M,
\end{equation}
where $a_O$ is an arbitrary element of $O$.
\end{theorem}

No hypothesis on the zonotope is needed. The left-hand side of \eqref{eq:trDM} has integer coefficients, although $\zeta^c_w$ may have complex values: this agrees with the fact that the integer-valued functions form a $W$-stable lattice in $\DM_c(X)$. The \emph{signed multiplicity} $\mt_w(C)$ and the element $\kappa_C$ also depend on $c$, which is understood. In absolute value, $\mt_w(C)$ is $0$ or the multiplicity $m_w(C)$ of \cref{sub:fixed}. The two sums differ only in the set over which they range: in the first one $C$ must span $M_\R$, in the second one it is enough that it spans it together with $(w-1)M_\R$. For $w=1$ they coincide, and they give $(t-1)^rM_X(1,t)=\sum_{C\text{ spans}}m(C)(t-1)^{|C|}$. The statement involves only the cyclic group generated by $w$: it holds for every automorphism $w$ of $M$ of finite order that preserves $X$ up to signs, and for every $c\in M_\R$ with $wc-c\in M$. In this form it will be applied to the flats of $X$ in the proof of \cref{thm:exact}.

\begin{proof}
Let $x\in\T^w$. The list $X_x$ is $w$-stable. Moreover, for $a\in O$, from $(wa)(x)=a(x)$ and $w^{l_O}a=s_Oa$ it follows that $a(x)=s_O\,a(x)$. Hence, if $s_O=-1$, one has $a(x)\in\{0,\frac12\}$ in $\R/\Z$.

\emph{Proof of \eqref{eq:trDM}.} We apply \cref{lem:local} to every $X_p$ in \eqref{eq:trloc} and exchange the sums: a sublist $C$ that spans $M_\R$ is contained in $X_p$ if and only if $p\in H_C$, and then $p\in P(X)$. The coefficient of $\prod_{O\subset C}(t^{l_O}-s_O)$ is $\mt_w(C)$.

\emph{Proof of \eqref{eq:intexp}.} For $x\in\T^w$ we write $t^{h_X(x)}=\prod_{O\subset X_x}\bigl((t^{l_O}-s_O)+s_O\bigr)$ and expand:
\[
\int_{\T^w}\zeta^c_w\,t^{\,h_X}\,d\chi=\sum_{C\ w\text{-stable}}\ \prod_{O\subset C}\bigl(t^{l_O}-s_O\bigr)\int_{\T^w\cap H_C}\zeta^c_w(x)\prod_{O\subset X_x\setminus C}s_O\ d\chi(x).
\]

\emph{The integrand is a character, up to sign.} An orbit $O\not\subset C$ with $s_O=1$ contributes $1$ to the product. One with $s_O=-1$ contributes $-1$ if $a_O(x)=0$ and $1$ if $a_O(x)=\frac12$, that is, it contributes $-e^{2\pi ia_O(x)}$. Hence on the compact group $K_C=\T^w\cap H_C$ the integrand is $\pm e^{2\pi i\kappa_C(x)}$, with $\kappa_C$ as in \eqref{eq:kappa} and sign $(-1)^{\#\{O\not\subset C:\,s_O=-1\}}$. The character $e^{2\pi i\kappa_C}$ is trivial on the identity component of $K_C$: so is $\zeta^c_w$, by \cref{lem:eps}, and so are the factors $e^{2\pi ia_O}$, which take values in $\{\pm1\}$. Hence the integrand is constant on every component of $K_C$. If $\dim K_C>0$ the integral vanishes, because every component has Euler characteristic zero. If $K_C$ is finite, the integral is $\mt_w(C)$, and by the orthogonality of characters it equals $(-1)^{\#\{O\not\subset C:\,s_O=-1\}}\,|K_C|$ if the character is trivial and $0$ otherwise: in any case it is an integer, even if $\zeta^c_w$ has complex values. Finally, $K_C$ is the annihilator in $\T$ of the subgroup $\langle C\rangle_\Z+(w-1)M$ of $M$, and by duality $e^{2\pi i\kappa_C}$ is trivial on $K_C$ if and only if $\kappa_C$ lies in that subgroup.
\end{proof}

\subsection{The extra terms and the points on the boundary}\label{sub:boundary}
The comparison between \eqref{eq:trDM} and \eqref{eq:intexp} reduces to understanding when $\mt_w(C)\ne0$ for a sublist $C$ that does not span $M_\R$.

\begin{definition}\label{def:elliptic}
Let $U\subset M_\R$ be a subspace with $wU=U$. It is called \emph{$w$-elliptic} if $w$ has no nonzero fixed vectors in $M_\R/U$, that is, if $w-1$ is invertible on $M_\R/U$. (An element of a Weyl group is usually called elliptic if it has no nonzero fixed vectors; here the condition is imposed on the action of $w$ on the quotient.)
\end{definition}

A $w$-elliptic subspace $U$ contains $M_\R^w$, because a vector fixed by $w$ has a fixed, hence zero, image in $M_\R/U$. For $w=1$ the only $w$-elliptic subspace is $M_\R$; $U=0$ is $w$-elliptic if and only if $w$ has no nonzero fixed vectors.

\begin{lemma}\label{lem:delta}
Let $w\in W$, let $C\subset X$ be $w$-stable, and put $U=\langle C\rangle_\R$ and $F=X\cap U$. Let $\nu\in N_\R$ vanish on $U$ and not on the elements of $X\setminus F$.
\begin{enumerate}
\item The set $\T^w\cap H_C$ is finite if and only if $U$ is $w$-elliptic.
\item One has $\displaystyle(1-w)\,\delta_\nu\equiv\sum_{O\subset X\setminus F,\ s_O=-1}a_O\pmod{(w-1)M}$.
\item One has $\displaystyle\kappa_C\equiv(1-w)(c+\delta_\nu)+\sum_{O\subset F\setminus C,\ s_O=-1}a_O\pmod{(w-1)M}$.
\item If $U$ is $w$-elliptic and $\mt_w(C)\ne0$, then $c+\delta_\nu\in M+U$.
\end{enumerate}
\end{lemma}
\begin{proof}
(1) The set $\T^w\cap H_C$ is finite if and only if $U+(w-1)M_\R=M_\R$, that is, if and only if $w-1$ is surjective, hence invertible, on $M_\R/U$.

(2) We split $\delta_\nu=\sum_O\delta^O$ according to the orbits $O\subset X\setminus F$. For a fixed $a\in O$ let $b_i=w^ia$ for $0\le i\le l=l_O$, so that $b_l=s_Ob_0$ and the elements of $O$ are the $b_i$, $i<l$, up to signs. Putting $\eta_i=\sgn\nu(b_i)$, which is defined because $\nu$ does not vanish on the elements of $X\setminus F$, one has $\delta^O=\frac12\sum_{i<l}\eta_ib_i$ and, since $wb_i=b_{i+1}$,
\[
(1-w)\,\delta^O=\tfrac12\Bigl[(\eta_0-s_O\eta_{l-1})\,b_0+\sum_{i=1}^{l-1}(\eta_i-\eta_{i-1})\,b_i\Bigr]\in M .
\]
Modulo $(w-1)M$ all the $b_i$ are congruent to $b_0$, and the sum of the coefficients is $\frac12(1-s_O)\eta_{l-1}$. Hence $(1-w)\delta^O\equiv0$ if $s_O=1$. If $s_O=-1$ one has $(1-w)\delta^O\equiv\pm b_0\equiv a_O$, because $2b_0=(1-w^l)b_0\in(w-1)M$. Summing over $O$ one obtains the statement.

(3) One has $(w^{-1}-1)c\equiv(1-w)c$ modulo $(w-1)M$, because the difference is $(w^{-1}-1)(1-w)c$ and $(1-w)c\in M$. By the definition \eqref{eq:kappa} of $\kappa_C$, the statement follows from (2).

(4) By \cref{thm:trace}, $\mt_w(C)\ne0$ is equivalent to $\kappa_C\in\langle C\rangle_\Z+(w-1)M$. The group $\langle C\rangle_\Z$ and the elements $a_O$ with $O\subset F$ are contained in $U$. Hence, by (3), the image of $(1-w)(c+\delta_\nu)$ in $M_\R/U$ lies in $(w-1)\overline M$, where $\overline M$ is the image of $M$. Since $w-1$ is invertible on $M_\R/U$, the image of $c+\delta_\nu$ lies in $\overline M$, that is, $c+\delta_\nu\in M+U$.
\end{proof}

\begin{lemma}[Extra terms and boundary points]\label{lem:boundary}
Let $C\subset X$ be $w$-stable, with $U=\langle C\rangle_\R\ne M_\R$, $\T^w\cap H_C$ finite and $\mt_w(C)\ne0$. Then $U$ is $w$-elliptic; in particular it contains every vector of $M_\R$ fixed by $w$. Moreover, for every $\nu\in N_\R$ which vanishes on $U$ and does not vanish on the elements of $X\setminus U$, the proper face $Z_X(\nu)$ contains a point of $c+M$.
\end{lemma}
\begin{proof}
The first statement is \cref{lem:delta}(1). By \cref{lem:delta}(4) one has $c+\delta_\nu\in M+U$, and \cref{lem:facecrit} applies.
\end{proof}

\subsection{The character as an integral}\label{sub:integral}
\begin{theorem}[The character as an integral]\label{thm:char}
Let $w\in W$.
\begin{enumerate}
\item If $\mt_w(C)=0$ for every $w$-stable $C\subset X$ which does not span $M_\R$ and has $\T^w\cap H_C$ finite, then
\begin{equation}\label{eq:char}
\tr\bigl(w\,|\,\DM_c(X)\bigr)(t)=\frac{P^c_w(t)}{\Delta_w(t)}.
\end{equation}
\item The condition in \textup{(1)} is satisfied if no proper face of $Z_X$ with $w$-elliptic space of directions contains points of $c+M$.
\item In particular, if the hypothesis $\Hc c$ holds for some $\varepsilon\in M_\R^W$, then \eqref{eq:char} holds for every $w\in W$.
\end{enumerate}
\end{theorem}
\begin{proof}
(1) By the definition \eqref{eq:P} of $P^c_w$, \eqref{eq:char} is equivalent to the equality of the left-hand sides of \eqref{eq:trDM} and of \eqref{eq:intexp}. Their difference is the sum of the terms $\mt_w(C)\prod_{O\subset C}(t^{l_O}-s_O)$ with $C$ not spanning $M_\R$ and $\T^w\cap H_C$ finite. (2) If one of these had $\mt_w(C)\ne0$, by \cref{lem:boundary} the subspace $U=\langle C\rangle_\R$ would be $w$-elliptic, and a proper face with space of directions $U$ would contain a point of $c+M$. (3) A $w$-elliptic subspace contains $M_\R^w$, hence it contains $\varepsilon$: the faces considered in~(2) are parallel to $\varepsilon$.
\end{proof}

We point out three special cases.
\begin{itemize}
\item For $w=1$ the condition in (2) is empty, and one recovers the fact that the Hilbert series of $\DM_c(X)$ is $M_X(1,t)$, with no hypothesis.
\item If $w$ is a reflection, the only proper $w$-elliptic subspace is the reflecting hyperplane $M_\R^w$: the condition concerns only the facets parallel to that hyperplane.
\item For $c=0$ one has $P^0_w(t)=M_{\pi_w(X)}(1,t)$: under $\Hc0$, the character of $\DM_0(X)$ at $w$ is the arithmetic Tutte polynomial of the list $\pi_w(X)$, evaluated at $(1,t)$ and divided by $\Delta_w(t)$.
\end{itemize}
The behaviour when the condition fails is described by \cref{thm:exact}.

\subsection{The case \texorpdfstring{$t=1$}{t=1}: points of the zonotope and multiplicities}\label{sub:t1}
When $W$ is a Weyl group, a point $s\in M_\R$ is \emph{dominant} if $\langle\alpha^\vee,s\rangle\ge0$ for every simple coroot $\alpha^\vee$, and \emph{strictly dominant} if all these inequalities are strict.

\begin{proposition}\label{prop:t1}
Assume $\Hc c$. Let $\DM^*_c(X)=\Z[c+M]/J^\nabla\,\Z[c+M]$, where $\Z[c+M]$ has as a basis the symbols $e^\lambda$, $\lambda\in c+M$, and $J^\nabla\subset\Z[M]$ is the ideal generated by the elements $\prod_{a\in A}(1-e^a)$, $A$ a cocircuit of $X$. It is the dual of $\DM_c(X)$~\textup{\cite[\S3.1]{CM}}.
\begin{enumerate}
\item The classes of the $e^s$, $s\in\Sc c$, are a basis of $\DM^*_c(X)\otimes\Qq$, permuted by $W$. Hence $\DM_c(X)$ is the permutation representation of $W$ on $\Sc c$, and $\tr(w\,|\,\DM_c(X))(1)$ is the number of the points of $\Sc c$ fixed by $w$. In particular, if the hypothesis holds for two vectors $\varepsilon$, the two permutation representations are isomorphic.
\item Let $W$ be a Weyl group. The part of $\DM^*_c(X)\otimes\Qq$ on which $W$ acts by $\det$ has as a basis the elements $\sum_{w\in W}\det(w)\,e^{ws}$, where $s$ ranges over the strictly dominant points of $\Sc c$. In particular the multiplicity of $\det$ in $\DM_c(X)$ is the number of these points. For $c=\rho$ they are the points $\lambda+\rho$, where $\lambda$ ranges over the set $\mathcal L$ of the dominant weights $\lambda\in M$ with $\lambda+\rho\in\Sc\rho$.
\item The invariants of $W$ in $\DM^*_c(X)\otimes\Qq$ have as a basis the sums $\sum_{s\in\mathcal O}e^s$ over the orbits $\mathcal O$ of $W$ in $\Sc c$. In particular the multiplicity of the trivial character in $\DM_c(X)$ is the number of all the orbits, not only of the free ones. If $W$ is a Weyl group and $c=0$, it is the number of the dominant weights that lie in $\Sc0$, that is, if $\varepsilon=0$, of the dominant weights in $Z_X$.
\end{enumerate}
\end{proposition}
\begin{proof}
(1) Let $u_0=\frac12\sum_{a\in X}a-c+u\varepsilon$, with $u>0$. Since $Z_X=\frac12\sum_{a\in X}a-\sum_{a\in X}[0,a]$, for $u$ small one has
\[
\Sc c-c=M\cap(Z_X-c+u\varepsilon)=M\cap\Bigl(u_0-\sum_{a\in X}[0,a]\Bigr).
\]
The theorem of Dahmen and Micchelli, in the form of~\cite[Theorem~13.21]{DCP11}, says that the restriction of functions from $\DM_0(X)$ to the set on the right is an isomorphism onto the space of all the functions on this set, provided that $u_0$ is \emph{regular}, that is, does not lie in $M+H$ for any hyperplane $H$ spanned by elements of $X$. We check that this is the case for $u$ small. If $\varepsilon\notin H$, this is clear, because $M+H$ is a discrete union of hyperplanes parallel to $H$. If $\varepsilon\in H$, let $\nu\ne0$ vanish on $H$: modulo $M+H$ one has $\frac12\sum_{a\in X}a\equiv\delta_\nu\equiv-\delta_\nu$, so that $u_0\in M+H$ would imply $c+\delta_\nu\in M+H$. By \cref{lem:facecrit}, the face $Z_X(\nu)$, whose space of directions is $H$ and which is therefore parallel to $\varepsilon$, would contain a point of $c+M$, contradicting the hypothesis.

Translating by $c$ we find that the restriction $\DM_c(X)\to\Cc^{\Sc c}$ is an isomorphism; it is equivariant, because $W$ preserves $Z_X$, $\varepsilon$ and $c+M$. The pairing $\langle e^\lambda,f\rangle=f(\lambda)$ between $\Cc[c+M]$ and the functions on $c+M$ is invariant under $W$, and $\DM_c(X)$ is the orthogonal of $J^\nabla\,\Cc[c+M]$, because $(\nabla_Af)(\lambda)=\langle\prod_{a\in A}(1-e^{-a})e^\lambda,f\rangle$ and $\prod_{a\in A}(1-e^{-a})$ is equal to $\prod_{a\in A}(1-e^a)$ up to an invertible element of $\Z[M]$. By duality the classes of the $e^s$, $s\in\Sc c$, are a basis of $\DM^*_c(X)\otimes\Cc$, hence of $\DM^*_c(X)\otimes\Qq$. Finally, a permutation representation is isomorphic to its dual.

(2) The stabilizer in $W$ of a point of $M_\R$ is generated by reflections~\cite[Theorem~1.12(c)]{Hum90}. If it is not trivial it contains an element of determinant $-1$, and the orbit does not contribute. The orbits with trivial stabilizer are those of the points that lie on no reflecting hyperplane, and each of them contains exactly one strictly dominant point~\cite[Theorem~1.12(b)]{Hum90}. Finally, since $\langle\alpha^\vee,\rho\rangle=1$ for every simple coroot $\alpha^\vee$~\cite[Ch.~VI, \S1, no.~10]{Bou}, a point $s\in\rho+M$ is strictly dominant if and only if $s-\rho\in M$ is dominant.

(3) The first part holds for every permutation representation. For $c=0$ one has $\Sc0\subset M$, and every orbit of $W$ in $M_\R$ meets the closed dominant chamber in exactly one point~\cite[Theorem~1.12(b)]{Hum90}.
\end{proof}

For arbitrary $t$ we speak of \emph{graded multiplicity}: that of $\det$ in $\DM_c(X)$ is the average over $W$ of $\det(w)\tr(w\,|\,\DM_c(X))(t)$, that of the trivial character is the average of $\tr(w\,|\,\DM_c(X))(t)$. If $\rho\in M$, $\DM_0(X)$ and $\DM_\rho(X)$ are the same representation: parts~(2) and~(3) read two different multiplicities off it.

\begin{remark}[Precedents]\label{rem:prec}
Part~(1) is the theorem of Dahmen and Micchelli with equivariance added. For unimodular lists it can also be derived from Holtz and Ron~\cite[Theorem~3.9]{HR11}; for graphs, with the action of the automorphisms, it is in~\cite[Theorem~3.3]{RRT}, where the coset is that of the \emph{break divisors}, which never meets the boundary. The action of $W$ on $\Sc\rho$, the expression of $|\mathcal L|$ as the average over $W$ of $\det(w)$ times the number of the points of $\Sc\rho$ fixed by $w$, and the computation of this number are in the proof of~\cite[Proposition~8.4]{SU26}, for quasi-symmetric representations; what is added here is the link with $\DM_\rho(X)$.
\end{remark}

The multiplicities of parts~(2) and~(3) are related to each other when the positive roots are part of the list. To state this we make the list explicit in the notation and write $P^c_{w,Y}$ for the polynomial \eqref{eq:P} of a list $Y$.

\begin{proposition}[Two multiplicities compared]\label{prop:twomult}
Let $W$ be a Weyl group, as in the main example of \cref{sub:data}, and let $X'$ be a list that spans $M_\R$ and is stable under $W$ up to signs. Then
\begin{equation}\label{eq:twomult}
\frac1{|W|}\sum_{w\in W}\det(w)\,\frac{P^\rho_{w,\,\Ph\sqcup X'}(t)}{\Delta_w(t)}=\frac1{|W|}\sum_{w\in W}\frac{P^0_{w,\,X'}(t)}{\Delta_w(t)} .
\end{equation}
Consequently, if $\Hc\rho$ holds for $\Ph\sqcup X'$ and $\Hc0$ holds for $X'$, the multiplicity of $\det$ in $\DM_\rho(\Ph\sqcup X')$ is equal, cograde by cograde, to that of the trivial character in $\DM_0(X')$.
\end{proposition}
\begin{proof}
For $x\in\T$ let $W_x$ be its stabilizer in $W$, let $\Phi_x^+$ be the set of the positive roots that vanish at $x$, so that $|\Phi_x^+|=h_{\Ph}(x)$, and let $D_x=\prod_{\alpha\in\Phi_x^+}\alpha$, a polynomial function on $N_\R$.

\emph{Step 1: the map $w\mapsto\zeta^\rho_w(x)$ is a character of $W_x$ with values $\pm1$, and $D_x(wy)=\zeta^\rho_w(x)\det(w)\,D_x(y)$ for $w\in W_x$.} Let $\tilde x\in N_\R$ be a lift of $x$. For $w\in W_x$ one has $w\tilde x=\tilde x+n_w$ with $n_w\in N$, and $\zeta^\rho_w(x)=e^{2\pi i\rho(n_w)}$ by the proof of \cref{lem:eps}. One has $n_{ww'}=n_w+wn_{w'}$, and $\rho(wn)-\rho(n)=(w^{-1}\rho-\rho)(n)\in\Z$ for $n\in N$; hence $w\mapsto\zeta^\rho_w(x)$ is a homomorphism. (So far $\rho$ could be replaced by any $c$.) Its values are $\pm1$ because $2\rho\in M$. Consider now the Weyl denominator
\[
a_\rho(y)=\sum_{w\in W}\det(w)\,e^{2\pi i\,(w\rho)(y)}=\prod_{\alpha\in\Ph}\bigl(e^{\pi i\alpha(y)}-e^{-\pi i\alpha(y)}\bigr),\qquad y\in N_\R .
\]
It satisfies $a_\rho(wy)=\det(w)a_\rho(y)$, and $a_\rho(y+n)=e^{2\pi i\rho(n)}a_\rho(y)$ for $n\in N$, because $w\rho-\rho\in M$. Putting $b(y)=a_\rho(\tilde x+y)$, for $w\in W_x$ we obtain
\[
b(wy)=a_\rho\bigl(w(\tilde x+y)-n_w\bigr)=e^{-2\pi i\rho(n_w)}\det(w)\,a_\rho(\tilde x+y)=\zeta^\rho_w(x)\det(w)\,b(y).
\]
In the product, the factors with $\alpha(\tilde x)\in\Z$ vanish at $y=0$ to the first order, and the others do not vanish. Hence the homogeneous part of lowest degree of $b$ is a nonzero multiple of $D_x$, and it satisfies the same transformation rule, because $W_x$ acts linearly.

\emph{Step 2: for every $x\in\T$,}
\begin{equation}\label{eq:pointwise}
t^{-h_{\Ph}(x)}\sum_{w\in W_x}\frac1{\det(t-w\,|\,M_\R)}=\sum_{w\in W_x}\frac{\zeta^\rho_w(x)\det(w)}{\det(t-w\,|\,M_\R)} .
\end{equation}
Let $\Cc[N_\R]$ be the algebra of polynomial functions on $N_\R$, let $\vartheta(w)=\zeta^\rho_w(x)\det(w)$, and let $\Cc[N_\R]^\vartheta$ be the space of the $f\in\Cc[N_\R]$ such that $f(wy)=\vartheta(w)f(y)$ for every $w\in W_x$. By Molien's formula, the Hilbert series of $\Cc[N_\R]^\vartheta$ is $\frac1{|W_x|}\sum_{w\in W_x}\vartheta(w)\det(1-qw\,|\,M_\R)^{-1}$, and that of the algebra of invariants $\Cc[N_\R]^{W_x}$ is given by the same formula with $\vartheta$ replaced by $1$. With $q=t^{-1}$, the left-hand side of \eqref{eq:pointwise} is therefore $|W_x|\,t^{-r}q^{\,h_{\Ph}(x)}$ times the Hilbert series of $\Cc[N_\R]^{W_x}$, and the right-hand side is $|W_x|\,t^{-r}$ times that of $\Cc[N_\R]^\vartheta$. It is therefore enough to show that $\Cc[N_\R]^\vartheta=D_x\cdot\Cc[N_\R]^{W_x}$. If $W_x$ is generated by reflections, this is a classical result on relative invariants~\cite{Stan77}. In general it is not: in \cref{ex:B}, for instance, the nonzero points of $\T$ fixed by a $3$-cycle have a stabilizer of order $3$. We therefore argue directly.

The inclusion $\supseteq$ is Step~1. Conversely, let $f\in\Cc[N_\R]^\vartheta$. For $\alpha\in\Phi_x^+$ the reflection $s_\alpha$ fixes $x$, because $s_\alpha\tilde x=\tilde x-\alpha(\tilde x)\,\alpha^\vee$ with $\alpha(\tilde x)\in\Z$ and $\alpha^\vee\in N$. The subgroup of $W_x$ generated by these reflections is the Weyl group of the root system $\Phi_x^+\cup(-\Phi_x^+)$, and it acts on $D_x$ by $\det$; hence $\vartheta=\det$ on it. Then $f$ changes sign under every $s_\alpha$, vanishes on the hyperplane $\alpha=0$ and is divisible by $\alpha$; since the roots in $\Phi_x^+$ are pairwise non-proportional, $f=D_x\,g$, and $g$ is invariant under $W_x$ because $f$ and $D_x$ transform in the same way.

\emph{Step 3.} For functions $f_w$ on $\T^w$ that take finitely many values, on definable sets, one has
\[
\sum_{w\in W}\int_{\T^w}f_w\,d\chi=\int_\T\ \sum_{w\in W_x}f_w(x)\,d\chi(x).
\]
We multiply \eqref{eq:pointwise} by $t^{\,h_{\Ph}(x)+h_{X'}(x)}$ and integrate over $\T$: since $h_{\Ph\sqcup X'}=h_{\Ph}+h_{X'}$, by \eqref{eq:P} the right-hand side becomes $\sum_w\det(w)P^\rho_{w,\,\Ph\sqcup X'}(t)/\Delta_w(t)$ and the left-hand side becomes $\sum_wP^0_{w,\,X'}(t)/\Delta_w(t)$. This is \eqref{eq:twomult}. The last statement follows from \cref{thm:char}.
\end{proof}

For graphs, the equality of the two multiplicities is a result of Reineke, Rhoades and Tewari~\cite[Proposition~5.1]{RRT}: there the isomorphism is the multiplication by the Vandermonde determinant. In the geometric setting of \cref{sub:motivation}, $\Ph\sqcup X'$ is the list of a representation $V=\mathfrak g\oplus V'$ containing the adjoint representation $\mathfrak g$. Granting the identity announced there, \eqref{eq:twomult} says that for such $V$ the stringy $E$-function is governed by the trivial character and by the list $X'$ of the weights of $V'$.

\subsection{An example of rank one}\label{sub:exA}
\begin{example}\label{ex:A}
Let $M=\Z$, $W=\{1,s\}$ with $s=-1$, and let $X=\{1^n\}$ be the list with $n$ copies of $1$. For $\SL_2$ (positive root $2$, $\rho=1$) it is the list of $V=(\Cc^2)^{\oplus n}$; for $\PGL_2$ (positive root $1$, $\rho=\frac12$) it is that of $V=\mathfrak{sl}_2^{\oplus n}$. There are two stable cosets, $c=0$ and $c=\frac12$: the first is that of $\rho$ for $\SL_2$, the second that of $\rho$ for $\PGL_2$.

\emph{The space.} The only cocircuit is $X$, and $\nabla_1^nf=0$ means that $f$ is a polynomial of degree less than $n$ in the variable $z\in c+\Z$. The function $z^j$ has cograde $n-1-j$, and $s$ sends it to $(-1)^jz^j$. Hence
\[
\tr(1\,|\,\DM_c(X))(t)=1+t+\dots+t^{n-1},\qquad \tr(s\,|\,\DM_c(X))(t)=\sum_{j=0}^{n-1}(-1)^j\,t^{\,n-1-j}=\frac{t^n-(-1)^n}{t+1}.
\]

\emph{The integral.} The fixed locus is $\T^s=\{0,\frac12\}$, with $h_X=n$ and $h_X=0$ at the two points, and $\zeta^c_s(\frac12)=e^{-2\pi ic}$, which is $1$ for $c=0$ and $-1$ for $c=\frac12$. Hence $\Delta_s=t+1$ and $P^c_s(t)=t^n+(-1)^{2c}$.

\emph{The comparison.} Formula \eqref{eq:char} holds at $s$ if and only if $(-1)^{2c}=-(-1)^n$, that is, for $n$ odd if $c=0$ and for $n$ even if $c=\frac12$. This is exactly the hypothesis $\Hc[0]c$: the endpoints $\pm\frac n2$ of the zonotope $Z_X=[-\frac n2,\frac n2]$ must not lie in $c+\Z$. When the hypothesis fails, $P^c_s/\Delta_s$ is not even a polynomial, and its difference from the trace is $(-1)^n\,\frac2{t+1}$: it is the term of the flat $F=\varnothing$ in \cref{thm:exact}.

\emph{The multiplicities.} For $n=5$ and $c=0$ one has $\Sc[0]0=\{-2,-1,0,1,2\}$, and $\DM_0(X)$ consists of the polynomials of degree at most $4$.
\begin{center}\small
\begin{tabular}{@{}llll@{}}
\toprule
character & powers of $z$ & graded multiplicity & value at $t=1$\\
\midrule
trivial & $z^4,\ z^2,\ 1$ & $1+t^2+t^4$ & $3$: dominant weights $0,1,2$ in $Z_X$\\
$\det$ & $z^3,\ z$ & $t+t^3$ & $2$: strictly dominant points $1,2$, i.e.\ $\mathcal L=\{0,1\}$\\
\bottomrule
\end{tabular}
\end{center}
The two lines are related to two different quotients: computing directly from~\cite[Theorem~1.9]{SU26} one finds $\Estr\bigl((\Cc^2)^{\oplus5}/\SL_2\bigr)=t^4(t+t^3)$ and $\Estr\bigl((\mathfrak{sl}_2\oplus(\Cc^2)^{\oplus5})/\SL_2\bigr)=t^6(1+t^2+t^4)$, in accordance with \cref{sub:motivation} and \cref{prop:twomult}.

\emph{Torsion.} For $X=\{2^n\}$ and $c=0$ the operator is $\nabla_2^n$, and the points $p$ for which $X_p$ spans are $0$ and $\frac12$: $\DM_0(X)$ consists of the functions $\varphi_0(z)+(-1)^z\varphi_1(z)$, with $\varphi_0,\varphi_1$ polynomials of degree less than $n$. It has dimension $2n$, the volume of $Z_X=[-n,n]$. The cograde has to be measured separately in the two summands.
\end{example}

\section{An equivariant multivariate arithmetic Tutte polynomial}\label{candsec}
\Cref{dmsec} answers the first question of the introduction: the equivariant version of $M_X(1,t)$ is the graded character of $\DM_c(X)$. To bring in the variable $x$ as well, the most natural idea is to make the combinatorial definition of $M_X(x,y)$ equivariant. In this section we show that this works for the multivariate arithmetic Tutte polynomial of~\cite{BM14}, but not for the arithmetic Tutte polynomial itself (\cref{rem:candidate}); the failure suggests the definition given in \cref{twosec}.

For $q\ge1$ let $\T[q]=\{x\in\T:qx=0\}$. The group $W$ permutes its points and preserves $h_X$: the space with basis $\T[q]$ is therefore a representation of $W$, graded by $h_X$. If $q$ is divisible by the exponents of the torsion groups of $M_w/\langle\pi_w(B)\rangle_\Z$, for every $w\in W$ and every $B\subset X$, the trace of $w$ is
\begin{equation}\label{eq:Bw}
\sum_{x\in\T[q]^w}t^{\,h_X(x)}=\mathcal B_w(q,t-1),\qquad \mathcal B_w(q,v)=\sum_{B\subset X}m_w(B)\,q^{\,r_w-\rk\pi_w(B)}\,v^{|B|}.
\end{equation}
Indeed $t^{h_X(x)}$ is the sum of $(t-1)^{|B|}$ over the $B\subset X_x$, and $\T[q]^w\cap H_B$ is the dual of $\bigl(M_w/\langle\pi_w(B)\rangle_\Z\bigr)\otimes\Z/q$, so it has $m_w(B)\,q^{r_w-\rk\pi_w(B)}$ elements. For $w=1$, $\mathcal B_1(q,v)$ is, up to the factor $q^{\,r}$, the multivariate arithmetic Tutte polynomial of~\cite{BM14} with all the variables equal to $v$; the family $(\mathcal B_w)_{w\in W}$ is an equivariant version of it. (For $X=\WW$, $\mathcal B_w(q,v)$ is the polynomial $\mathcal M_w(q,v,0)$ of~\cite[Definition~1.14]{SU26}, in which the roots do not appear.) For the values of $q$ considered above it is a genuine character; for $q=0$ it is a virtual character, because the value at $0$ of a polynomial in $q$ is an integer combination of its values at successive multiples of an integer. No hypothesis on the zonotope is needed, and cosets play no role.

The construction is largely known. The quasi-polynomiality in $q$ of the permutation character on $\T[q]$ is due to Uchiumi and Yoshinaga~\cite{UY}. That of the character on the complement of the arrangement modulo $q$, that is, the case $t=0$, is due to Uchiumi~\cite{Uch1}, who computes it for root systems in~\cite{Uch2}; it is an equivariant version of the characteristic quasi-polynomial of Kamiya, Takemura and Terao~\cite{KTT08}. Only the weight $t^{\,h_X}$ is added here. For $w=1$ and $t=0$ the left-hand side of \eqref{eq:Bw} counts the points of $\T[q]$ off the toric arrangement; in the graphical case these are essentially the proper arithmetic colourings of~\cite{DM13b}. For arbitrary $q$ such counts are quasi-polynomials in $q$; compare the Tutte quasi-polynomial of~\cite{BM14}, further studied in~\cite{DeM18}.

The link with \cref{dmsec} is the value at $q=0$. If $\zeta^c_w\equiv1$ for every $w$, for instance if $c=0$, then the integral of \cref{thm:char} is $\mathcal B_w(0,t-1)$, and under the hypothesis $\Hc c$ the theorem can be written without denominators: in the representation ring of $W$,
\[
[\DM_c(X)](t)\cdot\sum_{i=0}^r(-1)^i\,t^{\,r-i}\,[\Lambda^iM_\R]=\mathcal B(0,t-1),
\]
where $[\,\cdot\,](t)$ is the class of a graded representation and $\mathcal B(0,t-1)$ is the virtual character $w\mapsto\mathcal B_w(0,t-1)$. The left-hand side has the shape of a Koszul complex, and indeed the proof of \cref{lem:local} uses one.

\begin{remark}[A natural candidate, and why it fails]\label{rem:candidate}
The arithmetic Tutte polynomial is obtained from the multivariate one~\cite{BM14} by the formula $M_X(x,y)=(y-1)^{-r}\,\mathcal B_1\bigl((x-1)(y-1),\,y-1\bigr)$. The equivariant analogue of $(y-1)^r$ is $\det(y-w\,|\,M_\R)$, and one is led to the candidate
\[
\widehat M_w(x,y)=\frac{\mathcal B_w\bigl((x-1)(y-1),\,y-1\bigr)}{\det(y-w\,|\,M_\R)}=\frac{M_{\pi_w(X)}(x,y)}{\Delta_w(y)}\qquad(w\in W).
\]
For $x=1$ and $\zeta^c_w\equiv1$ it is the right-hand side of \eqref{eq:char}. However, already for the lists $X=\{1^n\}$ of \cref{ex:A} one has
\[
\widehat M_1(x,y)=x+y+\dots+y^{n-1},\qquad \widehat M_s(x,y)=\frac{y^n+1}{y+1}.
\]
If $n$ is even, $\widehat M_s$ is not a polynomial. If $n$ is odd, for $x=1$ one finds the character of $\DM_0(X)$, as expected; but the coefficient of $x$ is $1$ at $w=1$ and $0$ at $w=s$, and this is not a character of $W$, not even a virtual one. The candidate therefore treats the variable $y$ correctly, as long as the division is possible, but not the variable $x$. The remedy starts from a different expression of $M_X(x,y)$, as a sum over the flats, in which every summand can be replaced by a representation.
\end{remark}

\section{The polynomial in two variables and the exact formula}\label{twosec}
In this section we define the polynomial $M^W_X$ and prove \cref{main:B,main:C}. As in \cref{dmsec}, the element $c\in M_\R$ is arbitrary, with $wc-c\in M$ for every $w\in W$. The objects $\DM_F$, $\FF$ and $M^W_X$ defined below depend on $c$, which is understood.

\subsection{Flats and a filtered space of functions}\label{sub:def}
Grouping the sublists $A\subset X$ according to the flat $X\cap\langle A\rangle_\R$ one has
\begin{equation}\label{eq:flatsum}
M_X(x,y)=\sum_{F\text{ flat}}(x-1)^{r-\rk F}\,M_F(1,y),
\end{equation}
where $M_F$ is the arithmetic Tutte polynomial of the list $F$ in the lattice $M\cap U_F$. This suggests replacing $M_F(1,y)$ by a Dahmen--Micchelli space. In order to do this equivariantly one needs, for every flat, a coset and a sign; both are dictated by the filtered space of functions that we now describe.

\begin{definition}\label{def:flat}
Let $F$ be a flat of $X$.
\begin{itemize}
\item Consider the subset
\begin{equation}\label{eq:cosetF}
\Bigl(c+\tfrac12\textstyle\sum_{a\in X\setminus F}a+M\Bigr)\cap U_F
\end{equation}
of $U_F$, which is either empty or a coset $c_F+(M\cap U_F)$ of $M\cap U_F$. In the second case $\DM_F=\DM_{c_F}(F)$ is the Dahmen--Micchelli space of the list $F$ in the lattice $M\cap U_F$, consisting of functions on this coset and graded by cograde; if \eqref{eq:cosetF} is empty, $\DM_F=0$. For $F=\varnothing$ one has $U_F=0$, and $\DM_\varnothing$ is $\Cc$ or $0$.
\item The group $W$ permutes the flats, by $wF:=X\cap wU_F$; let $W_F=\{w\in W:wF=F\}$ be the stabilizer of $F$. For $w\in W_F$ we denote by $\sigma_F(w)=\prod_{O\subset X\setminus F}s_O$ the sign with which $w$ acts on $\prod_{a\in X\setminus F}a\in\mathrm{Sym}(M_\R)$ (\cref{sub:local}). It is a character of $W_F$.
\end{itemize}
\end{definition}

For $F=X$ one has $\DM_X=\DM_c(X)$ and $\sigma_X=1$. If $w\in W_F$, then $w$ preserves the coset \eqref{eq:cosetF}, because it changes both $c$ and $\frac12\sum_{a\in X\setminus F}a$ by elements of $M$; hence $W_F$ acts on $\DM_F$ by $(wf)(\lambda)=f(w^{-1}\lambda)$. None of these objects changes if the sign of some elements of $X$ is changed.

For a list $A$ consider the symmetric difference operator
\begin{equation}\label{eq:deltaF}
\tn_A=\prod_{a\in A}(\tau_{-a/2}-\tau_{a/2}),\qquad (\tau_vf)(\lambda)=f(\lambda-v),
\end{equation}
which transforms a function on $c+M$ into a function on $c+\frac12\sum_{a\in A}a+M$. It is the composition of $\nabla_A$ with a translation, and it changes sign when the sign of an element of $A$ is changed.

\begin{definition}\label{def:FF}
Let $\FF$ be the space of the functions $f\colon c+M\to\Cc$ such that, for every flat $F$, the function $\tn_{X\setminus F}f$ vanishes outside $U_F$. For $0\le i\le r+1$ let $\FF_i\subset\FF$ be the subspace of the $f$ with $\tn_{X\setminus F}f=0$ for every flat $F$ of rank $<i$.
\end{definition}

Up to a translation, $\FF$ is the space $\mathcal F(X)$ of De Concini, Procesi and Vergne~\cite{DPV1,DPV}. The subspaces $\FF_i$ are stable under $W$, and $\FF_0=\FF\supset\FF_1\supset\dots\supset\FF_r\supset\FF_{r+1}=0$. Moreover $\FF_r=\DM_c(X)$, because for $\rk F=r-1$ the sublists $X\setminus F$ are the cocircuits, and the other operators $\tn_{X\setminus F}$ with $F\ne X$ are multiples of those.

\begin{proposition}\label{prop:graded}
For $0\le i\le r$ the map $f\mapsto\bigl(\tn_{X\setminus F}f|_{U_F}\bigr)_{\rk F=i}$ induces an isomorphism of representations of $W$
\[
\FF_i/\FF_{i+1}\ \cong\bigoplus_{F\text{ flat},\ \rk F=i}\sigma_F\otimes\DM_F ,
\]
where, on the right-hand side, the sum over an orbit of flats is the representation induced from the representation $\sigma_F\otimes\DM_F$ of $W_F$. In particular $\FF$ is finite-dimensional, and $\FF\cong\bigoplus_F\sigma_F\otimes\DM_F$.
\end{proposition}
\begin{proof}
The kernel of the map on $\FF_i$ is $\FF_{i+1}$ by definition.

\emph{The image is contained in the direct sum.} Let $f\in\FF_i$ and let $F$ be a flat of rank $i$. A cocircuit of the list $F$ has the form $A=F\setminus F'$, with $F'$ a flat of rank $i-1$, and $\tn_A\tn_{X\setminus F}f=\tn_{X\setminus F'}f=0$. Since the elements of $A$ lie in $U_F$, the restriction of $\tn_{X\setminus F}f$ to $U_F$ is annihilated by $\nabla_A$. Hence it belongs to $\DM_F$.

\emph{Surjectivity.} Let $F$ be a flat of rank $i$ and let $g\in\DM_F$, extended by $0$ outside $U_F$. We choose $\nu\in N_\R$ which vanishes on $U_F$ and does not vanish on the elements of $X\setminus F$. Changing the signs of some elements of $X$, which changes the operators $\tn$ at most by a sign, we may assume that $\nu(a)>0$ for $a\in X\setminus F$, and we put
\[
f=\Bigl(\prod_{a\in X\setminus F}\ \sum_{k\ge0}\tau_{(k+\frac12)a}\Bigr)g .
\]
The sum is finite at every point, because $\nu$ is positive on the $a\in X\setminus F$ and $g$ is supported in $U_F$; it defines a function on $c+M$, and $\tn_{X\setminus F}f=g$. Let $F'$ be an arbitrary flat. If $F\subset F'$, then $\tn_{X\setminus F'}f$ is supported in $U_{F'}$, because only translations by elements of $F'$ remain. If $F\not\subset F'$, then $F\setminus F'$ contains a cocircuit of $F$, hence $\tn_{X\setminus F'}f=0$. It follows that $f\in\FF_i$, and that its components of rank $i$ other than the one of $F$ vanish.

\emph{Equivariance.} One has $w\,\tau_v=\tau_{wv}\,w$ for $w\in W$, hence $\tn_{X\setminus wF}(wf)=\pm w(\tn_{X\setminus F}f)$, and the sign is $\sigma_F(w)$ if $wF=F$. Therefore $W$ permutes the summands of the right-hand side as it permutes the flats, and $W_F$ acts on the summand of $F$ by $\sigma_F\otimes\DM_F$. The last statement follows, because the representations of $W$ are semisimple.
\end{proof}

Without the action of $W$, and for $c=\frac12\sum_{a\in X}a$, this is, up to a translation, a theorem of De Concini, Procesi and Vergne~\cite[Theorem~3.10]{DPV1}. What we add is the action of $W$, that is, the signs $\sigma_F$, and the arbitrary coset, that is, the fact that only some of the flats contribute.

\subsection{The definition}\label{sub:MW}
\begin{definition}\label{def:MW}
The \emph{$W$-equivariant arithmetic Tutte polynomial} of $X$, for the coset $c+M$, is the bigraded character of the graded space associated with $\FF$:
\begin{equation}\label{eq:MW}
M^W_X(x,y)=\sum_{i=0}^r(x-1)^{\,r-i}\,[\FF_i/\FF_{i+1}](y)=\sum_{F\text{ flat}}(x-1)^{\,r-\rk F}\ \bigl[\sigma_F\otimes\DM_F\bigr](y),
\end{equation}
where $\FF_i/\FF_{i+1}$ is graded by cograde through the isomorphism of \cref{prop:graded}.
\end{definition}

The trace of $w\in W$ on $M^W_X(x,y)$ is therefore
\begin{equation}\label{eq:trMW}
\sum_{F:\,wF=F}(x-1)^{r-\rk F}\,\sigma_F(w)\,\tr(w\,|\,\DM_F)(y).
\end{equation}
The name is justified by part~(3) of the next proposition; for the other cosets, $M^W_X$ takes into account only a part of the flats.

\begin{proposition}\label{prop:MWprop}
\begin{enumerate}
\item The coefficients of $M^W_X$, as a polynomial in $x-1$ and $y$, are genuine representations of $W$, not virtual ones. For $x=1$ only $F=X$ remains, and $M^W_X(1,y)=[\DM_c(X)](y)$.
\item For a flat $F\ne X$ one has $\DM_F\ne0$ if and only if the faces of $Z_X$ with space of directions $U_F$ contain points of $c+M$. Hence, under the hypothesis $\Hc[0]c$, $M^W_X(x,y)=[\DM_c(X)](y)$ does not depend on $x$.
\item For $c=\frac12\sum_{a\in X}a$ all the spaces $\DM_F$ are nonzero, and forgetting the action of $W$ one recovers $M_X(x,y)$.
\end{enumerate}
\end{proposition}
\begin{proof}
Part (1) is clear from the definition, and (2) is \cref{lem:facecrit}. (3) For this $c$ the coset of $F$ contains $\frac12\sum_{a\in F}a$; the graded dimension of $\DM_F$ is $M_F(1,y)$ for every nonempty coset (\cref{sub:space}), and one concludes by \eqref{eq:flatsum}.
\end{proof}

\begin{example}\label{ex:Atwo}
In \cref{ex:A} with $c=0$, for $n$ odd one has $\DM_\varnothing=0$ and $M^W_X=1+y\,{\det}+y^2+\dots+y^{n-1}$; for $n$ even $\DM_\varnothing=\Cc$, and $M^W_X=(x-1)+\det+\,y+y^2\,{\det}+\dots+y^{n-1}$.
\end{example}

\begin{remark}[Other variables and other specializations]\label{rem:special}
(1) In the variables $x$ and $y$ the arithmetic Tutte polynomial has non-negative coefficients~\cite{DM13}, but the coefficients of $M^W_X$ are in general only virtual representations. In \cref{ex:Atwo} with $n$ even the constant term is $\det-1$, and so it is in \cref{ex:B} below for $c=0$, where
\[
M^W_X(x,y)=x^2\,{\det}+x\,(1+\mathfrak h-2\,{\det})+({\det}-1)+y .
\]
The natural variables are $x-1$, which records the filtration, and $y$.

(2) Not every classical specialization of $M_X$ has an equivariant counterpart in $M^W_X$. In the same example $M^W_X(1-q,0)=q^2\,{\det}-q(1+\mathfrak h)+\mathfrak h$ has trace $q^2-1$ on a $3$-cycle, whereas the permutation character of $W$ on the points of $\T[q]$ off the toric arrangement vanishes there if $3$ does not divide $q$: hence $M^W_X$ does not specialize to the equivariant characteristic quasi-polynomial of~\cite{Uch1}. Similarly, for $c=\frac12\sum_{a\in X}a$ the number $M_X(0,1)$ counts the points of $c+M$ in the interior of $Z_X$~\cite{DM12}, but $M^W_X(0,1)$ is in general neither their permutation representation nor its product by $\det$. For instance, if $X$ consists of two copies of the positive roots of type $A_2$ and $c=0$, the values of $M^W_X(0,1)$ at the identity, at a reflection and at a $3$-cycle are $7$, $3$, $1$, and those of the permutation character are $7$, $1$, $1$. We do not know whether $M^W_X(0,1)$ has a natural interpretation; compare~\cite[Theorem~6.4]{MMP}.
\end{remark}

\begin{remark}[The unimodular case: the external zonotopal algebra]\label{rem:external}
In the unimodular case \eqref{eq:MW} has a precedent. For $Y\subset X$ let $\Pi_Y=\prod_{a\in Y}a\in\mathrm{Sym}(M_\R)$, and let $\mathcal P_+(X)$ be the space spanned by all the $\Pi_Y$: it is, by duality, the \emph{external} zonotopal algebra~\cite{HR11,AP10}. Grouping the $Y$ according to the flat $F=X\cap\langle X\setminus Y\rangle_\R$ one has
\[
\mathcal P_+(X)=\bigoplus_{F\text{ flat}}\Pi_{X\setminus F}\,\mathcal P(F),\qquad \mathcal P(F)=\langle \Pi_Y:\ Y\subset F,\ F\setminus Y\text{ spans }U_F\rangle .
\]
The sum is direct by a lemma of Orlik and Terao~\cite[Lemma~3.2]{OT}, and Berget~\cite[Theorem~1.1]{Ber10} deduces from it that the bigraded Hilbert series is the ordinary Tutte polynomial $T_X(1+x,y)$. As for $W$, it is enough to observe that $w\,\Pi_{X\setminus F}=\sigma_F(w)\,\Pi_{X\setminus F}$ if $wF=F$, and that $\mathcal P(F)$ is dual to $D(F)$~\cite[Theorem~3.8]{HR11}. Hence, if $X$ is unimodular and $c=\frac12\sum_{a\in X}a$, the character of $\mathcal P_+(X)$, graded by polynomial degree in the variable $q$, is
\[
q^{\,|X|-r}\,M^W_X(1+q,q^{-1}).
\]
For complete graphs with multiple edges the decomposition, with the action of $S_n$, is in~\cite[Theorem~3.8]{LRV}. With respect to these works, \eqref{eq:MW} adds the torsion points, that is, the arithmetic case, and the dependence on the coset, which determines the flats that contribute.
\end{remark}

\subsection{The points of the closed zonotope}\label{sub:closed}
\begin{theorem}\label{thm:closed}
$M^W_X(2,1)$ is the permutation representation of $W$ on $(c+M)\cap Z_X$. In other words, for every $w\in W$ the trace of $w$ on $M^W_X(2,1)$ is the number of points of $c+M$ in the closed zonotope $Z_X$ that are fixed by $w$.
\end{theorem}
\begin{proof}
By \cref{prop:graded}, $M^W_X(2,1)$ is the class of $\FF$. We show that the restriction $\FF\to\Cc^{(c+M)\cap Z_X}$ is an isomorphism; it is equivariant because $W$ preserves $Z_X$ and $c+M$.

(a) \emph{The restriction is injective.} Let $f\in\FF$ vanish on the points of $Z_X$; we show by induction on $i$ that $f\in\FF_i$. Let $f\in\FF_i$ and let $F$ have rank $i$. If $\lambda$ lies in the coset \eqref{eq:cosetF} and in the zonotope $Z_F$, then $\tn_{X\setminus F}f(\lambda)$ is a signed sum of values $f(\lambda+\frac12\sum_{a\in X\setminus F}\pm a)$, all at points of $Z_X$: it is $0$. An element of $\DM_F$ which vanishes on the points of the coset in $Z_F$ is zero, by the theorem of Dahmen and Micchelli~\cite[Theorem~13.21]{DCP11} applied to a generic and sufficiently small translate of $Z_F$, which contains no other points of the coset. Hence $f\in\FF_{i+1}$. At the step $i=r$, with $F=X$, one obtains $f=0$.

(b) \emph{The dimensions coincide.} By a formula of Ardila, Beck and McWhirter~\cite[Proposition~3.1]{ABM}, the number of points of $c+M$ in $Z_X$ is the sum of $m(B)$ over the linearly independent sublists $B\subset X$ for which $c+\frac12\sum_{a\in X}a\in M+\langle B\rangle_\R$. If $F$ is the flat spanned by $B$, this condition says that the coset \eqref{eq:cosetF} is nonempty. Grouping according to $F$ one obtains the sum of $M_F(1,1)=\dim\DM_F$ over the flats $F$ with nonempty coset, that is, $\dim\FF$.

The formula is stated in~\cite{ABM} for finite sets of vectors and for rational translates, but it holds in the generality needed here. The proof, based on the decomposition of the zonotope into half-open parallelepipeds, applies to lists with repetitions; see also~\cite[\S4]{MMP}. As for the translate, the conditions that enter in the count, namely the equations and inequalities that describe $Z_X$ at the finitely many points of $c+M$ near it, and the conditions $c+\frac12\sum_{a\in X}a\in M+\langle B\rangle_\R$, are affine in $c$ with rational coefficients. The vectors that satisfy the same equations as $c$ form an affine subspace defined over $\Qq$, in which the rational points are dense. If $c'$ is a rational point of it, sufficiently close to $c$, then the strict inequalities are preserved, and no new membership appears, because the sets $M+\langle B\rangle_\R$ are closed. Hence $c$ and $c'$ give the same counts.
\end{proof}

In the case $W=1$ the theorem says that the dimension of $\mathcal F(X)$ is the number of integer points of a zonotope, which is in~\cite{CM}. For $X$ unimodular and $c=\frac12\sum_{a\in X}a$ the theorem also follows from Holtz and Ron~\cite[Theorem~4.11]{HR11}, according to which the functions in $\mathcal P_+(X)$ interpolate uniquely the values at the points of $c+M$ in $Z_X$; for graphs see~\cite[Proposition~3.5]{RRT}. For the \emph{interior} points of graphical zonotopes, with arbitrary invariant translates, see~\cite[Theorem~6.4]{MMP}. In \cref{ex:A}, with $c=0$ and $n$ even, there are $n+1$ points and $s$ fixes only $0$: the dimension is $1+n$ and the trace of $s$ is $1+0$.

\subsection{The exact formula}\label{sub:exact}
\begin{theorem}[Exact formula]\label{thm:exact}
For every $w\in W$,
\begin{equation}\label{eq:exact}
\frac{P^c_w(t)}{\Delta_w(t)}=\sum_{\substack{F\text{ flat},\ wF=F\\ U_F\ w\text{-elliptic}}}\sigma_F(w)\ \frac{\det(1-w\,|\,M_\R/U_F)}{\det(t-w\,|\,M_\R/U_F)}\ \tr\bigl(w\,|\,\DM_F\bigr)(t).
\end{equation}
The term with $F=X$ is $\tr(w\,|\,\DM_c(X))(t)$. In particular \eqref{eq:char} holds for $w$ if and only if the sum of the terms with $F\ne X$ vanishes.
\end{theorem}
\begin{proof}
We group the terms of \eqref{eq:intexp} according to the flat $F=X\cap\langle C\rangle_\R$. By \cref{lem:delta}(1), only the flats with $U_F$ $w$-elliptic appear. Fix one of them, and let $U=U_F$, $M_U=M\cap U$ and $\overline M=M/M_U$; let $\nu$ vanish on $U$ and not on the elements of $X\setminus F$.

If the coset \eqref{eq:cosetF} is empty, then $F\ne X$ and $c+\delta_\nu\notin M+U$ by \cref{lem:facecrit}. Hence $\mt_w(C)=0$ for all the $C$ that span $U$, by \cref{lem:delta}(4), and also $\DM_F=0$. Otherwise let $c_F=c+\delta_\nu-m\in U$ with $m\in M$; this is an element of the coset. By \cref{lem:delta}(2) one has $(w-1)c_F\in M_U$, so \cref{thm:trace} applies to the lattice $M_U$, to the list $F$, to the group generated by $w$ and to $c_F$ in place of $c$. Let $\mt^F_w(C)$, $\kappa^F_C$ and $K^F_C$ be the objects corresponding to $\mt_w(C)$, $\kappa_C$ and $K_C=\T^w\cap H_C$. We compare them.
\begin{itemize}
\item \emph{The characters.} By \cref{lem:delta}(3), modulo $(w-1)M$ one has $\kappa_C\equiv(1-w)c_F+\sum_{O\subset F\setminus C,\,s_O=-1}a_O\equiv\kappa^F_C$. Moreover $M_U\cap(\langle C\rangle_\Z+(w-1)M)=\langle C\rangle_\Z+(w-1)M_U$, because $w-1$ is injective on $\overline M$. Hence $\mt_w(C)\ne0$ if and only if $\mt^F_w(C)\ne0$.
\item \emph{The orders.} For the same reason $|K_C|=|M/(\langle C\rangle_\Z+(w-1)M)|=|\overline M/(w-1)\overline M|\cdot|K^F_C|$, and the first factor is $\det(1-w\,|\,M_\R/U)$. The determinant is positive: the eigenvalues of $w$ on $M_\R/U$ are $-1$ and pairs of conjugate numbers of modulus $1$, different from $1$.
\item \emph{The signs.} The sign of $\mt_w(C)$ is $(-1)$ to the number of orbits $O\subset X\setminus C$ with $s_O=-1$, that of $\mt^F_w(C)$ is the same with $O\subset F\setminus C$. The ratio is $\sigma_F(w)$.
\end{itemize}
Therefore $\mt_w(C)=\sigma_F(w)\,\det(1-w\,|\,M_\R/U)\,\mt^F_w(C)$. Summing over the $C$ that span $U$ and using \eqref{eq:trDM} for $F$, the contribution of $F$ to the integral is $\sigma_F(w)\,\det(1-w\,|\,M_\R/U)\,\det(t-w\,|\,U)\,\tr(w\,|\,\DM_F)(t)$. We divide by $\det(t-w\,|\,M_\R)=\det(t-w\,|\,U)\det(t-w\,|\,M_\R/U)$.
\end{proof}

Part~(2) of \cref{thm:char} is the case in which all the $\DM_F$ with $F\ne X$ and $U_F$ $w$-elliptic vanish. For $w=1$ the only flat that contributes is $X$. The value at $t=1$ is discussed in \cref{cor:fixedpoints}.

\begin{corollary}[Poles]\label{cor:poles}
Let $w\in W$. The poles of the rational function $P^c_w(t)/\Delta_w(t)$ are roots of the polynomials $\det(t-w\,|\,M_\R/U_F)$, where $F\ne X$ ranges over the flats such that $wF=F$, $U_F$ is $w$-elliptic, and the faces of $Z_X$ with space of directions $U_F$ contain points of $c+M$. In particular they are roots of unity different from $1$.
\end{corollary}
\begin{proof}
The traces $\tr(w\,|\,\DM_F)(t)$ are polynomials, and $\DM_F\ne0$ if and only if the last condition holds, by \cref{prop:MWprop}(2). Since $U_F$ is $w$-elliptic, $1$ is not an eigenvalue of $w$ on $M_\R/U_F$.
\end{proof}

\begin{remark}\label{rem:irred}
\Cref{thm:exact} is particularly simple when the characteristic polynomial of $w$ on $M_\R$ is irreducible over $\Qq$: the only flats with $wF=F$ are then $\varnothing$ and $X$, and the term of $\varnothing$, when its coset is nonempty, is $\sigma_\varnothing(w)\det(1-w\,|\,M_\R)/\det(t-w\,|\,M_\R)$. This happens, for example, for the Coxeter elements of the Weyl groups of type $A_{p-1}$, $p$ prime, and of type $G_2$. In the second example of \cref{sub:motivation}, a term of this kind is responsible for the denominator of the stringy $E$-function.
\end{remark}

\subsection{An example of rank two: the hexagon}\label{sub:exB}
\begin{example}\label{ex:B}
Let $M=\Z\alpha\oplus\Z\beta$ be the root lattice of type $A_2$, with $W=S_3$, and let $X=\Ph=\{\alpha,\beta,\alpha+\beta\}$. This is the datum of $\PGL_3$. One has $\rho=\alpha+\beta\in M$, so $c=\rho$ and $c=0$ give the same coset; another stable coset is that of the fundamental weight $\omega_1=\frac13(2\alpha+\beta)$. The zonotope $Z_X$ is the hexagon whose vertices are the six roots (\cref{fig:hex}).

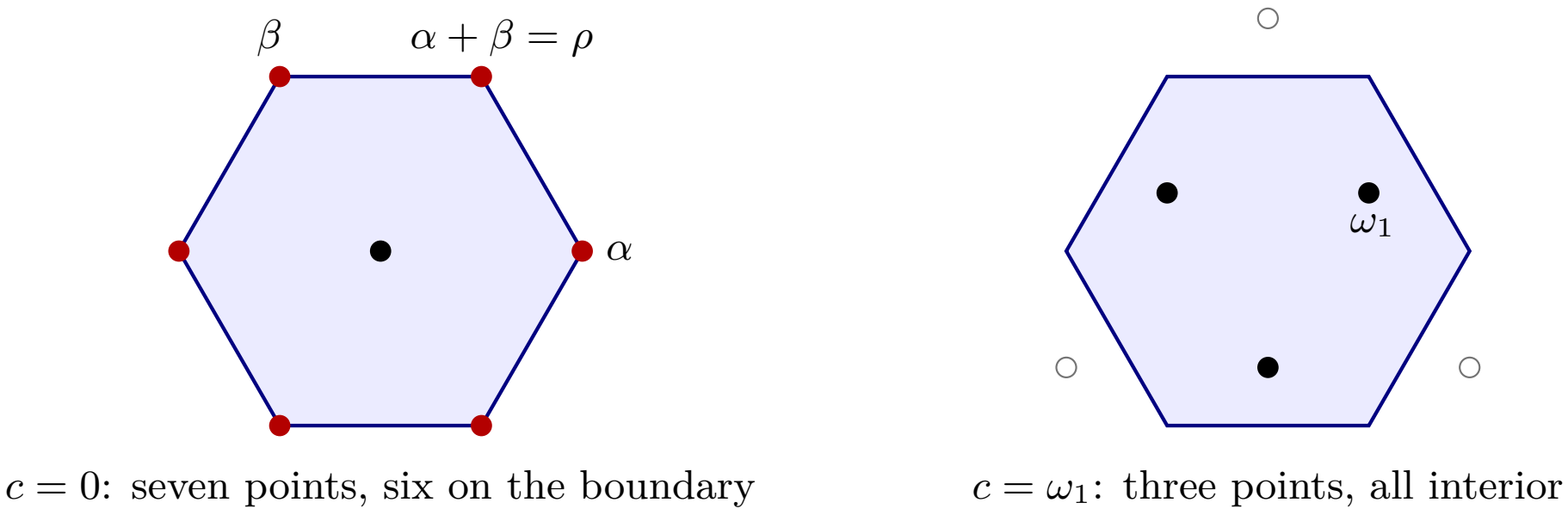
\begin{figure}[ht]
\centering
\begin{tikzpicture}[scale=1.55,every node/.style={font=\footnotesize}]
\newcommand{\hexa}{(1,0)--(0.5,0.866)--(-0.5,0.866)--(-1,0)--(-0.5,-0.866)--(0.5,-0.866)--cycle}
\begin{scope}
\fill[blue!8]\hexa;\draw[blue!50!black,thick]\hexa;
\foreach \p in {(1,0),(0.5,0.866),(-0.5,0.866),(-1,0),(-0.5,-0.866),(0.5,-0.866)}\fill[red!70!black]\p circle(1.5pt);
\fill[black](0,0)circle(1.5pt);
\node[right]at(1.03,0){$\alpha$};\node[above]at(-0.55,0.88){$\beta$};\node[above]at(0.6,0.88){$\alpha+\beta=\rho$};
\node[below]at(0,-1.0){$c=0$: seven points, six on the boundary};
\end{scope}
\begin{scope}[xshift=4.4cm]
\fill[blue!8]\hexa;\draw[blue!50!black,thick]\hexa;
\foreach \p in {(0.5,0.2887),(-0.5,0.2887),(0,-0.5774)}\fill[black]\p circle(1.5pt);
\foreach \p in {(0,1.1547),(1,-0.5774),(-1,-0.5774)}\draw[black!55]\p circle(1.4pt);
\node[below]at(0.52,0.27){$\omega_1$};
\node[below]at(0,-1.0){$c=\omega_1$: three points, all interior};
\end{scope}
\end{tikzpicture}
\caption{The zonotope of \cref{ex:B} with the points of the cosets $M$ and $\omega_1+M$. The full dots are the points in the zonotope, on the boundary or in the interior; the empty circles are points of $\omega_1+M$ outside the zonotope.}\label{fig:hex}
\end{figure}

\emph{The space.} The cocircuits are the three pairs of elements of $X$, and $P(X)=\{0\}$. Hence $\DM_c(X)$ consists, for every $c$, of the polynomials of degree at most $1$: the linear functions have cograde $0$ and form the dual of the reflection representation $\mathfrak h=M_\R\otimes\Cc$ of $S_3$, of dimension $2$, which is isomorphic to $\mathfrak h$; the constants have cograde $1$. The graded character is $\mathfrak h+t$, and $M_X(x,y)=x^2+x+y$.

\emph{The comparison.} Let $s$ be a reflection and $\gamma$ a $3$-cycle. The fixed locus $\T^\gamma$ consists of three points: $h_X$ is $3$ at $0$ and $0$ at the other two, where $\zeta^c_\gamma$ is $1$ for $c=0$ and takes as values the two primitive cube roots of unity, whose sum is $-1$, for $c=\omega_1$.
\begin{center}\small
\renewcommand{\arraystretch}{1.25}
\begin{tabular}{@{}lllll@{}}
\toprule
$w$ & $\Delta_w$ & $\tr(w\,|\,\DM_c(X))(t)$ & $P^{\,0}_w/\Delta_w$ & $P^{\,\omega_1}_w/\Delta_w$\\
\midrule
$1$ & $1$ & $2+t$ & $2+t$ & $2+t$\\
$s$ & $t+1$ & $t$ & $(t^2+t)/(t+1)=t$ & $t$\\
$\gamma$ & $t^2+t+1$ & $t-1$ & $(t^3+2)/(t^2+t+1)$ & $(t^3-1)/(t^2+t+1)=t-1$\\
\bottomrule
\end{tabular}
\end{center}
The third column does not depend on $c$, because $P(X)=\{0\}$. For $c=\omega_1$ the hypothesis $\Hc[0]{\omega_1}$ holds and \eqref{eq:char} is true for every $w$; for $t=1$ one finds the permutation representation on the three points, which are the weights of $\Cc^3$. For $c=0$ the hypothesis fails, and \eqref{eq:char} is false at $\gamma$:
\[
\frac{t^3+2}{t^2+t+1}=(t-1)+\frac3{t^2+t+1}.
\]
The last term is that of the flat $F=\varnothing$ in \cref{thm:exact}, that is, of the vertices: $\sigma_\varnothing(\gamma)=1$, $\det(1-\gamma)=3$, $\DM_\varnothing=\Cc$. For $s$, by contrast, the formula remains true, although there are points on the boundary: the vertices do not count, because $0$ is not $s$-elliptic, and no facet is parallel to the line fixed by $s$. This is the condition of \cref{thm:char}(2).

\emph{The two variables.} For $c=\omega_1$ one has $\DM_F=0$ for every flat $F\ne X$, and $M^W_X=\mathfrak h+y$. For $c=0$ the three flats of rank $1$ are permuted by $W$, each with $\DM_F$ of dimension $1$, and they give the representation $1+\mathfrak h$; the empty flat gives $\sigma_\varnothing=\det$. Hence
\[
M^W_X(x,y)=(x-1)^2\,{\det}+(x-1)(1+\mathfrak h)+\mathfrak h+y .
\]
Forgetting $W$ one recovers $(x-1)^2+3(x-1)+2+y=x^2+x+y$. At $(2,1)$ one obtains $\det+(1+\mathfrak h)+\mathfrak h+1$, that is, the trivial representation, for the origin, plus the regular representation, for the six vertices: this is \cref{thm:closed}. The external algebra gives a graded version: $q\,M^W_X(1+q,q^{-1})=1+\mathfrak h\,q+(1+\mathfrak h)\,q^2+{\det}\,q^3$ is the character of the space spanned by the products of distinct positive roots, from the empty product up to $\alpha\beta(\alpha+\beta)$.

\emph{The average over $W$.} For $c=0$ the average over $W$ of the fourth column is
\[
\tfrac16\Bigl[(2+t)+3t+2\,\frac{t^3+2}{t^2+t+1}\Bigr]=t+\frac1{t^2+t+1}.
\]
The first summand is the graded multiplicity of the trivial character in $\DM_0(X)$, the second comes from the vertices of the hexagon. This is the rational function that appears in the second example of \cref{sub:motivation}.
\end{example}

\subsection{When does the hypothesis hold?}\label{sub:when}
\begin{example}[The hypothesis is not necessary]\label{ex:notnec}
Let $M=\Z^2$, let $W=\{\pm1\}^2$ be generated by $(s,1)$ and $(1,s)$, which change the sign of one coordinate, let $c=(1,1)$ and
\[
X=\{(2,2),(2,-2),(2,0),(0,2),(1,0),(0,1)\}.
\]
This is the datum of $G=\SL_2\times\SL_2$, with $c=\rho$, and $X$ is the list of the representation $V=(\mathrm{Sym}^2\boxtimes\mathrm{Sym}^2)\oplus(\Cc^2\boxtimes1)\oplus(1\boxtimes\Cc^2)$, where $\mathrm{Sym}^2=\mathrm{Sym}^2\Cc^2$. On the boundary of $Z_X$ there are eight points of $c+M=M$, namely $(\pm2,\pm3)$ and $(\pm3,\pm2)$; since $M_\R^W=0$ one has $\varepsilon=0$, and $\Hc[0]c$ fails (\cref{fig:oct}). However, $\mt_w(C)=0$ for all the $w$-stable sublists $C$ that do not span $M_\R$ and for which $\T^w\cap H_C$ is finite; hence, by \cref{thm:char}(1), \eqref{eq:char} holds for every $w$. The graded characters are $t^4+4t^3+8t^2+12t+16$ at $w=1$, $t^4+2t^3+2t^2+2t$ at $(s,1)$ and $(1,s)$, and $t^4$ at $-1$.

\begin{figure}[ht]
\centering
\begin{tikzpicture}[scale=0.56,every node/.style={font=\footnotesize}]
\fill[blue!8](3.5,1.5)--(1.5,3.5)--(-1.5,3.5)--(-3.5,1.5)--(-3.5,-1.5)--(-1.5,-3.5)--(1.5,-3.5)--(3.5,-1.5)--cycle;
\draw[blue!50!black,thick](3.5,1.5)--(1.5,3.5)--(-1.5,3.5)--(-3.5,1.5)--(-3.5,-1.5)--(-1.5,-3.5)--(1.5,-3.5)--(3.5,-1.5)--cycle;
\foreach \x in {-3,...,3}\foreach \y in {-3,...,3}{\pgfmathtruncatemacro{\k}{abs(\x)+abs(\y)}\ifnum\k<5\fill[black](\x,\y)circle(2.2pt);\fi}
\foreach \p in {(2,3),(3,2),(-2,3),(-3,2),(2,-3),(3,-2),(-2,-3),(-3,-2)}\fill[red!70!black]\p circle(3pt);
\end{tikzpicture}
\caption{The zonotope of \cref{ex:notnec}, with the points of $M=\Z^2$ in the interior and the eight points on the boundary. The faces that contain the latter are not parallel to the coordinate axes.}\label{fig:oct}
\end{figure}
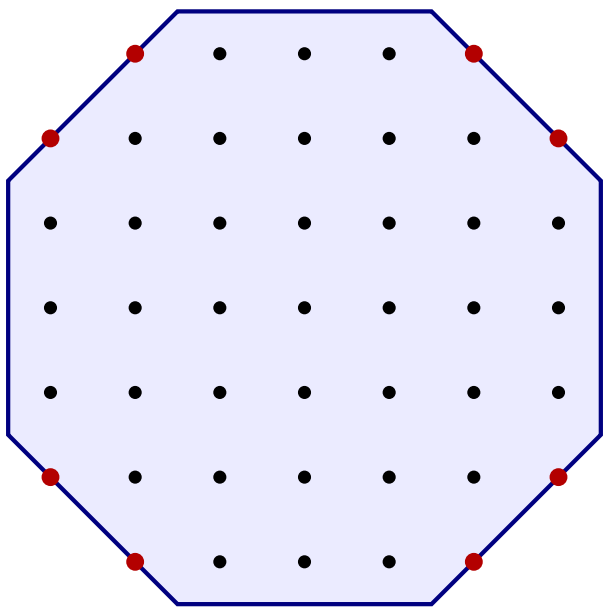
\begin{itemize}
\item For $w=-1$ one has $(w-1)M=2M$ and, by \eqref{eq:kappa}, $\mt_w(C)\ne0$ if and only if $\sum_{a\in X}a\in\langle C\rangle_\Z+2M$. The sum is $\equiv(1,1)$ modulo $2M$, while a sublist $C$ contained in a line generates modulo $2M$ only $0$, $\langle(1,0)\rangle$ or $\langle(0,1)\rangle$.
\item For $w=(1,s)$ the line $\langle C\rangle_\R$ must contain $(1,0)$, hence $C\subset\{(2,0),(1,0)\}$. The second coordinate of $\kappa_C$ is $-2+2+1$, which is odd; that of the elements of $\langle C\rangle_\Z+(w-1)M$ is even. The case $(s,1)$ is symmetric.
\end{itemize}
As a direct check for $w=-1$, at the four points of $\T[2]$ the function $h_X$ takes the values $6,5,5,4$, hence $P^c_w/\Delta_w=(t^6+2t^5+t^4)/(t+1)^2=t^4$. In \cref{thm:exact}, again for $w=-1$, the flats $\{(2,2)\}$ and $\{(2,-2)\}$ have $\DM_F\ne0$, but $w$ exchanges the two points of the coset of $F$ in $Z_F$ (for the first flat, $\pm(\frac12,\frac12)$), so the trace is $0$.
\end{example}

In parts~(1) and~(2) of the next statement, $W$ is the Weyl group of an irreducible root system, and $P$ and $Q$ denote its weight lattice and its root lattice; in the main example, $M=P$ means that $G$ is simple and simply connected, and $M=Q$ that $G$ is simple of adjoint type.

\begin{proposition}[When the hypothesis with $\varepsilon=0$ never holds]\label{prop:never}
If $c-\frac12\sum_{a\in X}a\in M$, the hypothesis $\Hc[0]c$ is false. This happens for every $X$ if $c\in M$ and $(M/2M)^W=0$; in particular, for $c=0$ and for $c=\rho$:
\begin{enumerate}
\item when $M=P$, except in type $C_n$ ($n\ge1$, with $C_1=A_1$ and $C_2=B_2$), that is, for $G$ simple and simply connected other than $\Sp_{2n}$;
\item when $M=Q$ and the index of $Q$ in $P$ is odd: in type $A_{n-1}$ with $n$ odd, that is, for $\PGL_n$ with $n$ odd, and in type $E_6$ (and in types $G_2$, $F_4$, $E_8$, already included in \textup{(1)}).
\end{enumerate}
\end{proposition}
\begin{proof}
The vertices of $Z_X$ are points $\frac12\sum_{a\in X}\pm a$, congruent to $\frac12\sum_{a\in X}a$ modulo $M$. Hence they lie in $c+M$ if and only if $c-\frac12\sum_{a\in X}a\in M$. Since $X$ is stable up to signs, the class of $\frac12\sum_{a\in X}a$ in $\frac12M/M\cong M/2M$ is invariant under $W$; if there are no nonzero invariants, $\frac12\sum_{a\in X}a\in M$.

Let $\alpha_i$ be the simple roots and $\alpha_i^\vee$ the simple coroots; for the Cartan matrices see~\cite[Ch.~VI, Plates]{Bou}. (1) Here $M=P$ and $\rho\in P$. An element $\lambda\in P$ is invariant modulo $2P$ if and only if $\langle\alpha_i^\vee,\lambda\rangle\,\alpha_i\in2P$ for every $i$. If no $\alpha_i$ lies in $2P$, all the $\langle\alpha_i^\vee,\lambda\rangle$ are even and $\lambda\in2P$. One has $\alpha_i\in2P$ only if the row of $\alpha_i$ in the Cartan matrix is even, and this happens only for the long simple root of type $C_n$, including $A_1=C_1$ and $B_2=C_2$. (2) Here $M=Q$, and $\rho\in Q$ because $2\rho\in Q$ and the order of $P/Q$ is odd. The $\alpha_i$ do not lie in $2Q$, so an element $\lambda\in Q$ invariant modulo $2Q$ lies in $2P$; if $\lambda=2\lambda'$ with $\lambda'\in P$, from $2\lambda'\in Q$ and $|P/Q|$ odd it follows that $\lambda'\in Q$.
\end{proof}

Thus, when $M$ is the weight lattice of an irreducible root system and $c\in\{0,\rho\}$, the hypothesis can hold only in type $C_n$; this also concerns~\cite[Theorem~1.19]{SU26} for symmetric representations of simple simply connected groups. In type $C_n$ it does hold for some lists: for instance, if $M=\Z^m$ and $X$ consists of $n$ copies of each vector of the standard basis, which is the list of the representation $(\Cc^{2m})^{\oplus n}$ of $\Sp_{2m}$, then $Z_X=[-\frac n2,\frac n2]^m$, and $\Hc[0]0$ holds if and only if $n$ is odd.

There are two ways to escape the conclusion of the proposition. If $M_\R^W\ne0$, for instance for $\GL_n$, one can take $\varepsilon\ne0$. If $2c\notin M$, the vertices of $Z_X$ never lie in $c+M$: this is the case of $c=\omega_1$ in \cref{ex:B}, and of the coset used in the proof of \cref{prop:typeA}.

\subsection{The value at \texorpdfstring{$t=1$}{t=1}: equivariant volumes}\label{sub:vol}
\begin{proposition}\label{prop:vol}
Let $w\in W$, and let $\Vol_{M^w}$ be the volume on $M^w_\R$ normalized with respect to the lattice $M^w$.
\begin{enumerate}
\item $\displaystyle\frac{M_{\pi_w(X)}(1,1)}{\Delta_w(1)}=\Vol_{M^w}(Z_X^w)$, where $Z_X^w$ is the part of $Z_X$ fixed by $w$.
\item $P^c_w(1)/\Delta_w(1)$ is equal to this volume if $(c+M)\cap M_\R^w\ne\varnothing$, and it is $0$ otherwise.
\end{enumerate}
\end{proposition}
\begin{proof}
(1) Let $\mathrm{av}=\frac1k\sum_{i<k}w^i$ be the average over the powers of $w$, with $k$ the order of $w$. It is the projection of $M_\R$ onto $M_\R^w$ with kernel $(w-1)M_\R$, so it induces an isomorphism $M_w\otimes\R\cong M^w_\R$, which sends $\pi_w(m)$ to $\mathrm{av}(m)$ and the image of $M^w$ to $M^w$. Moreover $\mathrm{av}(Z_X)=Z_X^w$: the inclusion $\subset$ holds because $Z_X$ is convex and stable under $w$, the other one because $\mathrm{av}$ fixes the points of $Z_X^w$. Let $\overline M_w$ be the quotient of $M_w$ by its torsion and let $\tau$ be the order of the torsion. From the formula for the volume of a zonotope~\cite[Proposition~2.2]{Mo12}, $M_{\pi_w(X)}(1,1)=\tau\cdot\Vol_{\overline M_w}(\pi_w(Z_X))$. On the other hand $\Delta_w(1)$ is the order of $M/(M^w+(w-1)M)$, that is, of the quotient of $M_w$ by the image of $M^w$, which does not meet the torsion: $\Delta_w(1)=\tau\cdot[\overline M_w:\im M^w]$. The quotient is the volume with respect to $\im M^w\cong M^w$.

(2) By \cref{lem:P}, $(t-1)^{r_w}P^c_w(t)$ is the sum \eqref{eq:expand}, in which $|B|\ge r_w$: for $t=1$ only the $B$ with $|B|=r_w$ matter. For such a $B$ the homomorphism $x\mapsto(a(x))_{a\in B}$ is surjective already on the identity component of $\T^w$, hence $\T^w\cap H_B$ meets every component of $\T^w$. If $\zeta^c_w$ is not identically $1$, its sum over the finite group $\T^w\cap H_B$ is therefore $0$; if it is, the sum is $m_w(B)$ and one obtains $P^c_w(1)=M_{\pi_w(X)}(1,1)$. One concludes by \cref{lem:eps}.
\end{proof}

\begin{corollary}\label{cor:fixedpoints}
For every $w\in W$, the number of points of $c+M$ in the closed zonotope $Z_X$ that are fixed by $w$ is
\[
\frac{P^c_w(1)}{\Delta_w(1)}+\sum_F\sigma_F(w)\,\tr(w\,|\,\DM_F)(1),
\]
where $F$ ranges over the flats such that $wF=F$ and $U_F$ is not $w$-elliptic. The first summand is $\Vol_{M^w}(Z_X^w)$ if $(c+M)\cap M_\R^w\ne\varnothing$, and it is $0$ otherwise.
\end{corollary}
\begin{proof}
By \cref{thm:closed} and \eqref{eq:trMW} the number of fixed points is the sum of $\sigma_F(w)\tr(w\,|\,\DM_F)(1)$ over all the flats with $wF=F$. For $t=1$ the quotients of determinants in \eqref{eq:exact} are equal to $1$, so the flats with $U_F$ $w$-elliptic contribute $P^c_w(1)/\Delta_w(1)$, which is computed by \cref{prop:vol}.
\end{proof}

For $w=1$ this is the decomposition of the number of points of the zonotope into its volume and the contributions of the proper flats. For $X=\Ph$ in type $A$, with $M$ the root lattice, the volume in \cref{prop:vol}(1) is $n^{m-2}\gcd(l_1,\dots,l_m)$, where $l_1,\dots,l_m$ are the lengths of the cycles of $w\in S_n$: this is the theorem of Ardila, Schindler and Vindas-Meléndez~\cite{ASV}. For $X=\Ph$ in every type, part~(1) is equation~(10) of~\cite{SU26}, in the proof of their Proposition~8.7; the argument is the same, and here we only observe that it holds for every list $X$. For graphical zonotopes see also~\cite[\S3]{EKS}.

\emph{The link with equivariant Ehrhart theory.} This theory, introduced by Stapledon~\cite{St11} and further developed in~\cite{St23,DD23}, studies the lattice points of a polytope as a representation of a group of symmetries; the case of the permutahedron of type $A$ is in~\cite{ASuV}, and the non-equivariant Ehrhart theory of zonotopes in terms of $M_X$ is in~\cite{DM12}. For $t=1$, formula \eqref{eq:char}, \cref{prop:t1}(1) and \cref{prop:vol} give a statement of this kind: under $\Hc c$, the number of the points of $\Sc c$ fixed by $w$ is the volume of $Z_X^w$, or $0$.

\subsection{Strictly dominant points and shifted cosets}\label{sub:shift}
In this subsection $W$ is a Weyl group, as in the main example of \cref{sub:data}.

\begin{corollary}\label{cor:shift}
Assume $\Hc c$. Then the graded multiplicity of $\det$ in $\DM_c(X)$ is
\[
\frac1{|W|}\sum_{w\in W}\det(w)\,\frac{P^{\,c}_w(t)}{\Delta_w(t)},
\]
and the number of strictly dominant points of $\Sc c$ is
\[
\frac1{|W|}\sum_{\substack{w\in W\\ (c+M)\cap M_\R^w\ne\varnothing}}\det(w)\,\Vol_{M^w}(Z_X^w).
\]
\end{corollary}
\begin{proof}
The first statement is \cref{thm:char}. By \cref{prop:t1}(2) the number of strictly dominant points of $\Sc c$ is the multiplicity of $\det$ in $\DM_c(X)$, that is, the value at $t=1$ of the first expression, which is computed by \cref{prop:vol}.
\end{proof}

The corollary applies in particular to the following cosets. Let $\overline G\to G$ be a finite cover with $\overline G$ connected reductive, let $M_{\overline G}\supset M$ be the character lattice of its maximal torus, and let $\varpi\in M_{\overline G}$; in combinatorial terms, $M_{\overline G}$ is a lattice containing $M$ with finite index on which the coroots take integer values. For $w\in W$ the vector $w\varpi-\varpi$ is an integer combination of roots, because $s_\alpha\varpi=\varpi-\langle\alpha^\vee,\varpi\rangle\alpha$ for every root $\alpha$; hence $c=\rho+\varpi$ is an admissible choice. Let $\mathcal L_\varpi$ be the set of the dominant weights $\lambda\in\varpi+M$ with $\lambda+\rho\in\Sc{\rho+\varpi}$. The strictly dominant points of $\Sc{\rho+\varpi}$ are the points $\lambda+\rho$ with $\lambda\in\mathcal L_\varpi$: if $s$ is such a point, $\langle\alpha_i^\vee,s\rangle$ is a positive integer for every simple root $\alpha_i$, so the weight $\lambda=s-\rho$ is dominant; the converse is clear. Hence, if $\Hc{\rho+\varpi}$ holds,
\begin{equation}\label{eq:Lvarpi}
|\mathcal L_\varpi|=\frac1{|W|}\sum_{\substack{w\in W\\ (\rho+\varpi+M)\cap M_\R^w\ne\varnothing}}\det(w)\,\Vol_{M^w}(Z_X^w).
\end{equation}
For $\varpi=0$ this is the set $\mathcal L$ of \cref{prop:t1}.

\begin{example}\label{ex:shift}
Let $M$ and $W$ be as in \cref{ex:B}, let $X$ consist of two copies of each positive root, and let $\varpi=\omega_1$. Here $Z_X$ is the hexagon with sides of double length, and its boundary contains no points of $\omega_1+M$. One finds $\mathcal L_\varpi=\{\omega_1\}$, with graded multiplicity $t$. More generally, for $e$ copies of the positive roots of type $A_{n-1}$ the coset of $e\rho+\omega_1$ always avoids the boundary (Step~1 of the proof of \cref{prop:typeA}); for $n$ odd the coset of $\rho$ never avoids it (\cref{prop:never}).
\end{example}

\begin{remark}[Non-commutative resolutions]\label{rem:nccr}
The sets $\mathcal L_\varpi$ have the following meaning in the setting of \cref{sub:motivation}; it is not used in this paper. A \emph{non-commutative crepant resolution} (NCCR) of $V/G$ is a non-commutative algebra, the endomorphism algebra of a suitable module over $\Cc[V]^G$, which plays the role of a crepant resolution of singularities. The theorem of Špenko and Van den Bergh~\cite[Theorem~1.6.4]{SVdB17}, in the corrected form of \cref{rem:SU}, says the following. Let $V$ be symmetric and generic, let $X=\WW$, and assume that $\Hc{\rho+\varpi}$ holds and that $\mathcal L_\varpi\ne\varnothing$. Then the weights in $\mathcal L_\varpi$ define a \emph{twisted} NCCR of $V/G$, with $|\mathcal L_\varpi|$ summands; for $\varpi\in M$ it is an ordinary NCCR.

The number of summands should be compared with the \emph{stringy Euler characteristic} $\cs(V/G)$, that is, the value of $\Estr(V/G)$ at $t=1$. For $\varpi\in M$ they are equal, by a theorem of Satriano and Usatine~\cite[Theorems~1.3 and~1.19]{SU26}. In general, by~\cite[Theorem~1.13 and Proposition~3.4]{SU26} and \cref{prop:vol}(1), $\cs(V/G)$ is the sum in \eqref{eq:Lvarpi}, extended however to the $w$ with $(\rho+M)\cap M_\R^w\ne\varnothing$. For $\varpi\notin M$ this set of elements $w$ is in general different from the one in \eqref{eq:Lvarpi}, and the number $|\mathcal L_\varpi|$ of summands of a twisted NCCR need not be equal to $\cs(V/G)$.

We give two illustrations. In \cref{ex:A}, Špenko and Van den Bergh~\cite[Theorem~1.4.5 and \S8]{SVdB17} find an NCCR for $\SL_2$ if $n$ is odd; for $\PGL_2$ they find one if $n$ is even, and a twisted NCCR if $n$ is odd: these are the cases in which $\Hc[0]0$, respectively $\Hc[0]{1/2}$ and $\Hc[0]0$, hold. In \cref{ex:shift} the list is that of $V=\mathfrak{sl}_3\oplus\mathfrak{sl}_3$ for $G=\PGL_3$; up to the traces of the two matrices, the twisted NCCR is the non-commutative trace ring of two generic $3\times3$ matrices~\cite[\S9]{SVdB17}, and a twisted NCCR exists for any number of copies of $\mathfrak{sl}_n$~\cite[Theorem~1.4.7]{SVdB17}. Here $|\mathcal L_\varpi|=1$, while $\cs(V/G)=\frac43$ by the second example of \cref{sub:motivation}: the difference comes from the $3$-cycles, which count for $\rho+M$ and not for $\rho+\omega_1+M$.
\end{remark}

\section{Type \texorpdfstring{$A$}{A}: complete graphs and powers of the Steinberg character}\label{typeAsec}
In type $A$, \cref{thm:char} gives a closed formula, for all ranks simultaneously, both for $\DM(X)$ and for $M^W_X$.

\subsection{Notation}\label{sub:typeAnot}
Let $\mathbf e_1,\dots,\mathbf e_n$ be the standard basis of $\Z^n$ and let $M=\{v\in\Z^n:\sum_iv_i=0\}$ be the root lattice of type $A_{n-1}$, with $W=S_n$. For $e\ge1$ let $X_{n,e}$ be the list with $e$ copies of each $\mathbf e_i-\mathbf e_j$, $i<j$: it is the list of the complete graph with edges of multiplicity $e$, and $\frac12\sum_{a\in X_{n,e}}a=e\rho$. For $n=1$ one has $M=0$, the list is empty, and all the spaces have dimension $1$.

Let $p_1,p_2,\dots$ be the power sums, $h_j$ the complete symmetric functions, $s_\lambda$ the Schur functions. If $w$ is a permutation with cycles of lengths $l_1,\dots,l_k$, we put $p_w=p_{l_1}\cdots p_{l_k}$. The \emph{Frobenius characteristic} of a graded representation $E$ of $S_n$ is~\cite[\S I.7]{Mac}
\[
\ch E=\frac1{n!}\sum_{w\in S_n}\tr(w\,|\,E)(t)\ p_w .
\]
Let $\hat p_k=p_k/(t^k-1)$, and let $h_j[\hat p]$ be the function $h_j$, written in the $p_k$, with each $p_k$ replaced by $\hat p_k$; in the usual plethystic notation this is $h_j\bigl[\tfrac{p_1}{t-1}\bigr]$. Finally let $\mu$ be the Möbius function and, for $d\ge1$, let $\psi_d$ be the homomorphism that sends $p_k$ to $p_{dk}$ and each of the variables $t$, $u$, $z$ to its $d$-th power, and fixes the constants. The \emph{plethystic} exponential and logarithm, which are inverse to each other, are~\cite[\S2.2]{LRV}
\[
\Exp(f)=\exp\Bigl(\sum_{d\ge1}\tfrac1d\,\psi_d(f)\Bigr),\qquad \Log(1+f)=\sum_{d\ge1}\tfrac{\mu(d)}d\,\psi_d\bigl(\log(1+f)\bigr).
\]

\subsection{The generating functions}\label{sub:typeAthm}
\begin{proposition}[Type $A$]\label{prop:typeA}
Let $e\ge1$, and let
\[
\mathcal H_e(z)=1+\sum_{n\ge1}(-1)^{en}\,t^{\,e\binom n2}\,h_n[\hat p]\,z^n .
\]
\begin{enumerate}
\item For every coset $c+M$ stable under $S_n$ one has $\DM_c(X_{n,e})\cong D(X_{n,e})$, and
\[
\sum_{n\ge1}(-1)^{en}\ \ch D(X_{n,e})\ z^n=(t-1)\,\Log\mathcal H_e(z).
\]
\item If $c=e\rho$, the polynomial $M^W_{X_{n,e}}(x,y)$, in the variables $u=x-1$ and $t=y$, where $t$ records the cograde, is given by
\[
1+u\sum_{n\ge1}(-1)^{en}\ \ch M^W_{X_{n,e}}(1+u,t)\ z^n=\Exp\bigl(u\,(t-1)\,\Log\mathcal H_e(z)\bigr).
\]
\end{enumerate}
\end{proposition}
The signs $(-1)^{en}$ make the formulas uniform in $e$: they absorb the characters $\zeta^c_w$ in the proof of~(1), and the signs $\sigma_F$ in the proof of~(2).

\begin{proof}
We fix $n$ and write $X=X_{n,e}$.

\emph{Step 1: the choice of $c$.} The list $X$ is unimodular, because it comes from a graph~\cite[Example~2.1]{HR11}. Hence, if $X_p$ spans $M_\R$, it also generates $M$, and $p=0$: one has $P(X)=\{0\}$ and $\DM_c(X)=e_0D(X)$. By \eqref{eq:trloc} the character of $\DM_c(X)$ is that of $D(X)$, for every $c$. We then choose $c=e\rho+\omega_1$, with $\omega_1=\mathbf e_1-\frac1n\sum_i\mathbf e_i$, and we show that $\Hc[0]c$ holds. A flat $F\ne X$ corresponds to a partition of $\{1,\dots,n\}$ into at least two blocks, and $U_F$ consists of the vectors whose coordinates have sum zero on every block. By \cref{lem:facecrit} the faces with space of directions $U_F$ contain points of $c+M$ if and only if $c+\frac12\sum_{a\in X\setminus F}a\in M+U_F$. Now
\[
c+\tfrac12\sum_{a\in X\setminus F}a=\omega_1+\sum_{a\in X\setminus F}a+\tfrac12\sum_{a\in F}a\ \in\ \omega_1+M+U_F ,
\]
and $\omega_1\notin M+U_F$: on a block $b$ that does not contain $1$ the coordinates of $\omega_1$ have sum $-|b|/n$, which is not an integer. Therefore no proper face contains points of $c+M$, and by \cref{thm:char}(3), for every $w\in S_n$ with cycles of lengths $l_1,\dots,l_k$,
\begin{equation}\label{eq:A-a}
\tr\bigl(w\,|\,D(X)\bigr)(t)=\frac{t-1}{\prod_j(t^{l_j}-1)}\int_{\T^w}\zeta^c_w\,t^{\,h_X}\,d\chi ,
\end{equation}
because $\det(t-w\,|\,M_\R)=\prod_j(t^{l_j}-1)/(t-1)$.

\emph{Step 2: the fixed points and the character.} One has $N=\Z^n/\Z(1,\dots,1)$ and $\T=(\R/\Z)^n/(\R/\Z)$, where $\R/\Z$ acts by translating all the coordinates, and $(wx)_i=x_{w^{-1}(i)}$. A point $x\in\T$ is fixed by $w$ if and only if there is $s\in\R/\Z$, which does not depend on the representative, with
\begin{equation}\label{eq:A-b}
x_{w^{-1}(i)}=x_i+s\qquad\text{for every }i.
\end{equation}
Going around a cycle of length $l$ one sees that $ls=0$. Hence $\T^w=\bigsqcup_s\T^w_s$, a finite union over the $s$ whose order $d$ divides the lengths of all the cycles of $w$; in particular $d$ divides $n$. On $\T^w_s$ one has
\begin{equation}\label{eq:A-c}
\zeta^c_w=(-1)^{e(n-n/d)}\,e^{2\pi is}.
\end{equation}
Indeed, choose real lifts $\tilde x_i$ of $x_i$ and $\tilde s=j/d$ of $s$, with $j$ an integer prime to $d$; then $\tilde x_{w^{-1}(i)}=\tilde x_i+\tilde s+k_i$ with $k_i\in\Z$, and summing over $i$ one finds $\sum_ik_i=-n\tilde s$. By the proof of \cref{lem:eps}, $\zeta^c_w(x)=e^{2\pi i\langle k,c\rangle}$ with $k=(k_i)$. One has $\langle k,\omega_1\rangle=k_1+\tilde s$, which gives the factor $e^{2\pi is}$. From $\rho=\sum_i(\frac{n+1}2-i)\mathbf e_i$ one then has $\langle k,\rho\rangle\equiv-\frac{n+1}2\,n\tilde s=-\frac nd\cdot\frac{(n+1)j}2$ modulo $\Z$. If $d$ is odd one can choose $j$ even, and $\zeta^\rho_w=1$. If $d$ is even, then $n$ is even and $j$ is odd, so $(n+1)j$ is odd and $\zeta^\rho_w=(-1)^{n/d}$. In both cases $\zeta^\rho_w=(-1)^{n-n/d}$, whence \eqref{eq:A-c}.

\emph{Step 3: the integral as a coefficient.} Let $Y_s\subset(\R/\Z)^n$ be the set of the solutions of \eqref{eq:A-b}, so that $\T^w_s=Y_s/(\R/\Z)$, and for every multiple $m$ of $d$ let
\[
A_{w,s}(m)=\sum_x t^{\,h_X(x)},\qquad x\in Y_s\cap\bigl(\tfrac1m\Z/\Z\bigr)^n .
\]
We show that these numbers are the values, at the multiples $m$ of $d$, of a polynomial in $m$, which we still denote by $A_{w,s}(m)$, and that
\begin{equation}\label{eq:A-d}
\int_{\T^w_s}t^{\,h_X}\,d\chi=\text{coefficient of }m\text{ in }A_{w,s}(m).
\end{equation}
To this end we divide $Y_s$ into strata. A point of $Y_s$ is determined by the value of $x$ on one element of each cycle of $w$. We call two cycles equivalent if these values differ by an element of the group $\langle s\rangle=\frac1d\Z/\Z$. For a fixed equivalence relation, with $\ell$ classes, and for fixed differences within each class, one obtains a stratum
\[
\Omega\cong\{(y_1,\dots,y_\ell)\in(\R/\Z)^\ell:\ y_a-y_b\notin\langle s\rangle\text{ for }a\ne b\},
\]
on which $h_X$ is constant. The number of points of $\Omega$ with coordinates in $\frac1m\Z/\Z$ is $m(m-d)(m-2d)\cdots(m-(\ell-1)d)$: this is a polynomial with no constant term, and the coefficient of $m$ is $\prod_{j=1}^{\ell-1}(-jd)$. The quotient $\Omega/(\R/\Z)$ is identified with the points of $\Omega$ with $y_1=0$. Choosing $y_2,y_3,\dots$ one after the other, $y_{j+1}$ varies in a circle minus $jd$ points, which has Euler characteristic $-jd$. Since $\chi$ is multiplicative in fibrations~\cite[Ch.~4, \S2]{vdD}, $\chi(\Omega/(\R/\Z))=\prod_{j=1}^{\ell-1}(-jd)$, the same number. Summing over the strata one obtains \eqref{eq:A-d}.

\emph{Step 4: the generating function.} We fix $d$ and $s$ of order $d$. There are $m/d$ classes of $\frac1m\Z/\Z$ modulo $\langle s\rangle$. Given $x\in Y_s\cap(\frac1m\Z/\Z)^n$, for every class $\alpha$ let $I_\alpha=\{i:x_i\in\alpha\}$. By \eqref{eq:A-b} $I_\alpha$ is stable under $w$, and $w$ permutes cyclically the $d$ sets on which $x$ is constant, which therefore all have $|I_\alpha|/d$ elements. Hence
\[
h_X(x)=e\,d\,\sum_\alpha\binom{|I_\alpha|/d}2 .
\]
For a fixed $I_\alpha$, the values of $x$ on $I_\alpha$ can be chosen in $d^{\,\cyc(w|I_\alpha)}$ ways, where $\cyc$ is the number of cycles: $d$ choices for each cycle, which are compatible because the lengths are multiples of $d$. Let $\hat p_w=\prod_i\hat p_{l_i}$. Summing over $w$, a function that depends on $w$ only through the restrictions to the blocks of a stable ordered partition of $\{1,\dots,n\}$ has as its exponential generating function a product~\cite[\S5.1]{EC2}. Hence
\[
\sum_{n\ge0}\frac{z^n}{n!}\sum_{\substack{w\in S_n\\ d\,|\,l_i\ \forall i}}\hat p_w\,A_{w,s}(m)=K_d(z)^{m/d},\qquad K_d(z)=\sum_{j\ge0}t^{\,ed\binom j2}\,\frac{z^{dj}}{(dj)!}\sum_{\substack{w\in S_{dj}\\ d\,|\,l_i\ \forall i}}d^{\,\cyc(w)}\,\hat p_w .
\]
Without the powers of $t$, by the exponential formula $K_d$ would be
\[
\exp\Bigl(\sum_{k\ge1}d\,\hat p_{dk}\frac{z^{dk}}{dk}\Bigr)=\psi_d\Bigl(\exp\sum_{k\ge1}\hat p_k\frac{z^k}k\Bigr)=\sum_{j\ge0}\psi_d\bigl(h_j[\hat p]\bigr)z^{dj},
\]
because $\psi_d(\hat p_k)=\hat p_{dk}$ and $\sum_jh_jz^j=\exp\sum_kp_kz^k/k$~\cite[\S I.2]{Mac}. Comparing the coefficients of $z^{dj}$ one has $K_d=\psi_d(\mathcal H^\circ)$, with $\mathcal H^\circ(z)=\sum_{j\ge0}t^{\,e\binom j2}h_j[\hat p]z^j$. The coefficient of $m$ in $K_d^{m/d}=\exp(\frac md\log K_d)$ is $\frac1d\log K_d=\frac1d\psi_d(\log\mathcal H^\circ)$.

We now put together \eqref{eq:A-a}, \eqref{eq:A-c} and \eqref{eq:A-d}. The elements of order $d$ of $\R/\Z$ satisfy $\sum_se^{2\pi is}=\mu(d)$, hence, if $[z^n]$ denotes the coefficient of $z^n$,
\[
\ch D(X_{n,e})=(t-1)\sum_{d\,|\,n}(-1)^{e(n-n/d)}\,\frac{\mu(d)}d\,[z^n]\,\psi_d\bigl(\log\mathcal H^\circ(z)\bigr).
\]
Since $\mathcal H_e(z)=\mathcal H^\circ((-1)^ez)$ and $\psi_d$ fixes the constants, $[z^n]\psi_d(\log\mathcal H_e)=(-1)^{en/d}[z^n]\psi_d(\log\mathcal H^\circ)$. Multiplying by $(-1)^{en}$ and summing over $n$ one obtains~(1).

\emph{Step 5: part \textup{(2)}.} Let now $c=e\rho$. To the flat $F$ there corresponds a partition $\beta$ of $\{1,\dots,n\}$ with $|\beta|=r-\rk F+1$ blocks. One has $\DM_F\ne0$ by \cref{prop:MWprop}(3), and $F$ is the disjoint union of the lists $X_b$ of the blocks, which lie in subspaces in direct sum. The cocircuits of $F$ are those of the single $X_b$, hence $\DM_F\cong\bigotimes_{b\in\beta}D(X_b)$, and the cograde is additive. By \eqref{eq:trMW},
\[
u\,(-1)^{en}\,\ch M^W_X(1+u,t)=\frac1{n!}\sum_{w\in S_n}p_w\sum_{\beta:\,w\beta=\beta}(-1)^{en}\,u^{|\beta|}\,\sigma_F(w)\,\tr\Bigl(w\,\big|\,\bigotimes_{b\in\beta}D(X_b)\Bigr)(t).
\]
The summand is a product over the orbits of $w$ in $\beta$. Consider an orbit of $d$ blocks $b,wb,\dots,w^{d-1}b$, each with $m$ elements, and let $v$ be the restriction of $w^d$ to $b$; its conjugacy class does not depend on the choice of $b$ in the orbit. The orbit contributes as follows.
\begin{itemize}
\item \emph{The trace} is $\tr(v\,|\,D(X_b))(t^d)$, because $w$ permutes cyclically the $d$ factors.
\item \emph{The cycles} of $w$ on the union of the blocks have length $d$ times that of the cycles of $v$: the contribution to $p_w$ is $\psi_d(p_v)$.
\item \emph{The signs.} The permutation $w$ acts on the product of all the elements of $X$ with the sign $\det(w)^e$, and on that of the elements of $F$ with a sign that splits over the orbits; the factor of our orbit is $\det(v)^e$, the sign with which $w^d$ acts on the product of the elements of $X_b$. Hence $\sigma_F(w)$ is the product over the orbits of $\bigl((-1)^{dm-\cyc(v)}(-1)^{m-\cyc(v)}\bigr)^e=(-1)^{e(dm-m)}$, and together with the factor $(-1)^{edm}$ that comes from $(-1)^{en}$ what remains is $(-1)^{em}$.
\end{itemize}
Altogether the contribution of the orbit is $\psi_d$ applied to $u\,(-1)^{em}\,\tr(v\,|\,D(X_b))(t)\,p_v$. It remains to count the pairs formed by a permutation $w$ of $dm$ elements and a partition of the $dm$ elements into $d$ blocks of $m$ elements that $w$ permutes cyclically. There are $\frac{(dm)!}{(m!)^dd!}$ partitions and, for each of them, $(d-1)!$ cyclic orders of the blocks. Once these are fixed, together with a block $b$, the permutation $w$ is given by $d$ bijections $b\to wb\to\dots\to w^{d-1}b\to b$, and every permutation $v$ of $b$ is the composition of exactly $(m!)^{d-1}$ of the choices. Hence, for every class function $\phi$ on $S_m$, the sum of $\phi(v)$ over all the pairs is
\[
\frac{(dm)!}{(m!)^dd!}\,(d-1)!\,(m!)^{d-1}\sum_{v\in S_m}\phi(v)=\frac{(dm)!}{d}\cdot\frac1{m!}\sum_{v\in S_m}\phi(v).
\]
By the exponential formula the left-hand side of~(2) is therefore
\[
\exp\Bigl(\sum_{d\ge1}\frac1d\,\psi_d\Bigl(u\sum_{m\ge1}(-1)^{em}\,\ch D(X_{m,e})\,z^m\Bigr)\Bigr),
\]
and one concludes by~(1).
\end{proof}

Both formulas have been checked by computer against a direct computation of the traces on all the conjugacy classes of $S_n$, for $n\le4$ and $e\le3$, and for $n=5$ and $e=1$. For $n=3$ and $e=1$, where $X=\Ph$ is the list of \cref{ex:B}, they give
\[
\ch D(X)=s_{21}+t\,s_3,\qquad \ch M^W_X(1+u,t)=u^2\,s_{111}+u\,(s_3+s_{21})+s_{21}+t\,s_3 .
\]

\subsection{The meaning: tensor powers of the Steinberg character}\label{sub:steinberg}
By duality, $D(X_{n,e})$ is the central zonotopal algebra of the complete graph with edges of multiplicity $e$~\cite[Theorem~3.8]{HR11}. Reineke, Rhoades and Tewari~\cite[\S5.3]{RRT} observe that its graded Frobenius characteristic remained elusive, and they relate its multiplicities to the Donaldson--Thomas invariants of certain quivers. In a recent paper, Letellier and Rodriguez Villegas~\cite{LRV} identify it with the cohomology of a quiver variety, and describe its decomposition into irreducible representations. Recall that the \emph{unipotent characters} $U_\lambda$ of the finite group $\GL_n(\mathbb F_q)$ are certain irreducible characters indexed by the partitions $\lambda$ of $n$; we index them so that $U_{(n)}$ is the trivial character and $U_{(1^n)}=\St$ is the Steinberg character. Let $\alpha$ be a character of $\mathbb F_q^*$ of order $n$, which exists if $n$ divides $q-1$, and let $\lambda'$ be the transpose of the partition $\lambda$. In the notation of this paper and for $c=e\rho$, Theorems~3.6 and~3.7 of~\cite{LRV} say that, for $X=X_{n,e}$,
\[
\ch M^W_X(1,q)=\sum_\lambda\bigl\langle\St^{\otimes(e+1)},\,U_\lambda\otimes(\alpha\circ\det)\bigr\rangle\,s_{\lambda'},\qquad \ch M^W_X(2,q)=\sum_\lambda\bigl\langle\St^{\otimes(e+1)},\,U_\lambda\bigr\rangle\,s_{\lambda'} .
\]
The second identity holds for every $q$, the first one for the $q$ for which $\alpha$ exists; in both of them the multiplicities are polynomials in $q$. The translation amounts to a computation with degrees. Their space $\Phi^{j,k}_n$ is spanned by the products $\Pi_Y$ with $|Y|=k$ and $X\setminus Y$ with $j$ connected components, that is, it is the part of degree $k$ of $\bigoplus_{|\beta|=j}\Pi_{X\setminus F}\mathcal P(F)$ (\cref{rem:external}); the exponent of $q$ in their Theorem~3.7 is $|X|-r-k+j-1$, which is the cograde in $D(F)$.

For example, from the formula for $n=3$, $\St\otimes\St$ contains the trivial character of $\GL_3(\mathbb F_q)$ once, $U_{21}$ twice and $\St$ with multiplicity $1+q$; for $q=2$ we verified the values $1$, $2$ and $3$ directly, by summing over the semisimple classes. The polynomial in two variables therefore has a meaning in the representation theory of the finite groups $\GL_n(\mathbb F_q)$, and \cref{thm:closed} describes its value at $q=1$. With this translation, part~(2) of \cref{prop:typeA} can also be derived from part~(1) by means of~\cite[Corollary~3.10]{LRV}. To the best of our knowledge, the closed formula of part~(1) is new: it gives an answer, in the form of a generating function, to the problem of determining the graded Frobenius characteristic mentioned at the beginning of this subsection. It is a special case of \cref{thm:char}, which holds for every list, and its proof does not use finite groups of Lie type.

\subsection*{Use of AI tools}
The author used the AI system Claude (Anthropic) for computer checks of the formulas and for the final revision of the text.

\end{document}